\documentclass[11pt]{amsart}
\usepackage{amsmath,amsthm,amsfonts,amssymb,verbatim,eucal, mathrsfs}
\usepackage{tikz-cd}
\usepackage{mathrsfs}% fancy script letters
\usepackage[all]{xy}
\usepackage{mathtools}
\usepackage[outdir=./]{epstopdf} 
\usepackage{enumitem} 

\usepackage{aliascnt}%alias counter for cleverref, for "Diagram" instead
\usepackage{hyperref}% order of hyperref and showkeys matters
\hypersetup{colorlinks=true,citecolor=blue!70!black,linkcolor=red!60!black,linktocpage=true}% change the way hyperrefs appear

\usepackage[capitalise,nameinlink]{cleveref}% Cleverref must be last package
\crefname{enumi}{part}{parts}% Refer to items as "Part"
\crefname{prop}{Proposition}{Propositions}% Refer to several
\crefname{thm}{Theorem}{Theorems}% Refer to several
\Crefname{diagram}{Diagram}{Diagrams}
\creflabelformat{diagram}{#2(#1)#3}

\numberwithin{equation}{section}

\newtheorem{thm}[equation]{Theorem} 
\newtheorem{prop}[equation]{Proposition}
\newtheorem{lemma}[equation]{Lemma} 
\newtheorem{cor}[equation]{Corollary}
\newtheorem{example}[equation]{Example}
\newtheorem{remark}[equation]{Remark}
\newtheorem{definition}[equation]{Definition}

\DeclareRobustCommand\longtwoheadrightarrow{\relbar\joinrel\twoheadrightarrow}

\DeclareMathOperator{\End}{End}
\DeclareMathOperator{\Ext}{Ext}
\DeclareMathOperator{\gr}{gr}

\DeclareMathOperator{\Span}{Span}
                                              
\DeclareMathOperator{\op}{op}

\newcommand{\Hilb}{\textup{Hilb}}
\newcommand{\C}{\mathcal{C}}

\newcommand{\X}{_X}
\newcommand{\alphax}{\alpha_{\X}}
\newcommand{\betax}{\beta_{\X}}
\newcommand{\lambdax}{\lambda_{\X}}
\newcommand{\A}{A}% Can change here $A$ fancy script $\sA$ or just regular $A$
\newcommand{\chabl}{\cH_{\lambda,\alpha,\beta}}

\newcommand{\pr}{ {\rm{pr}} }%projection
\newcommand{\BBB}{B}
\newcommand{\sA}{A }

\newcommand{\R}{\mathcal{R}}
\newcommand{\RR}{\mathscr{R} }
\newcommand{\PP}{\mathscr{P}} 
\renewcommand{\P}{\mathcal{P}}

\newcommand{\LH}{{\rm{lh}}}

\newcommand{\sd}{_{\DOT}}%adds a sub dot for a chain complex
\newcommand{\B}{{\bf B}} % unreduced bar
\newcommand{\BB}{\mathbb{B}} % reduced bar
\DeclareMathOperator{\AW}{AW}
\DeclareMathOperator{\EZ}{EZ}

\DeclareMathOperator{\AWt}{\AW^{\tau}}
\DeclareMathOperator{\EZt}{{\EZ^{\tau}}}
\newcommand*\xbar[1]{%
  \hbox{%
    \vbox{%
      \hrule height 0.5pt % The actual bar
      \kern0.2ex%         % Distance between bar and symbol
      \hbox{%
        \kern-0.0em%      % Shortening on the left side
         \ensuremath{#1 }% %making room on right side
        \kern-.1em%      % Shortening on the right side
              }%
    }\hphantom{.}% % making blank space on right side
  }%
}
 
\newcommand{\ttp}{S \ot_{\tau} \Ho}
\newcommand{\hooklongrightarrow}{\lhook\joinrel\longrightarrow} %long hook arrows embeds
\newcommand{\NN}{\mathbb N}
\newcommand{\DOT}{\setlength{\unitlength}{1.2pt}\begin{picture}(2.5,2)
               (1,1)\put(2.5,2.5){\circle*{2}}\end{picture}}

\newcommand{\Hom}{\mbox{\rm Hom\,}}

\newcommand{\F}{\mathcal F}

\renewcommand{\ker}{\mbox{\rm Ker\,}}

\newcommand{\ot}{\otimes}
\newcommand{\ott}{\otimes_{\tau}}

\newcommand{\Ho}{H}% symbol for other algebra in twisted tensor product
\newcommand{\cH}{\mathcal{H}}
  
\newcommand{\ZZ}{\mathbb{Z}}

\newcommand{\HH}{{\rm HH}}
\newcommand{\Wedge}{\textstyle\bigwedge} %NOTE: We really need this in textstyle
\begin{document} 
 \nocite{*} % mark the references which are not cited

 \begin{abstract}
   We consider the deformation theory of
   twisted tensor product algebras
   with focus on twists
   by Koszul algebras.  
   We describe all PBW deformations
   by examining graded deformations and their fibers 
   through the lens of Hochschild cohomology.
   Results apply to Ore and double Ore extensions
    and
    skew Clifford algebras and their generalizations, for example,
    as well as finite group actions and Hopf algebra actions.
\end{abstract}

\title[Deformations and twists]
{Deformations and twists by Koszul algebras}
        
\date{December 12, 2026.}  
 
%%%%%%%%%%%%%%%%%%%%%%%%%%
% BELOW IS COMMENTED OUT FOR NOW  
% BECAUSE IT IS NOT COMPILING CORRECTLY ON SARAH'S COMPUTER
%\subjclass[2020]{16E40}
%%%%%%%%%%%%%%%%%%%%



\author{A.\ V.\ Shepler}
\address{Department of Mathematics, University of North Texas,
Denton, TX 76201, USA}
\email{ashepler@unt.edu}
\author{S.\  Witherspoon}
\address{Department of Mathematics\\Texas A\&M University\\
College Station, TX 77843, USA}\email{sjw@tamu.edu} 

\maketitle
%\setcounter{tocdepth}{1}%So subsections don't show in table of contents
%\tableofcontents 

%%%%%%%%%%%%%%%%%%%%%%%%%%%%%%%%%%%%%%%%%%%%%%%%%%%%%%%%%%%%
%%%%%%%%%%%%%%%%%%%%%%%%%%%%%%%%%%%%%%%%%%%%%%%%%%%%%%%%%%%%
%%%%%%%%%%%%%%%%%%%%%%%%%%%%%%%%%%%%%%%%%%%%%%%%%%%%%%%%%%%%
\section{Introduction}\label{Intro}

Many compelling algebras in noncommutative ring theory, representation
theory, and combinatorics capture some disruption to inherent symmetry.
Such symmetry may stem from the action of a group or Hopf algebra,
or from some set of rewriting rules for expressing elements in a
canonical form,
for example.
Various treatments in the literature often focus on special
cases, such as assuming that a symmetry-encoding subalgebra is
semisimple or finite-dimensional.
This is not the case in many settings of interest however.
Here we explore more general settings and suitable methods to handle them.
Instead of asking which aspects of an algebra are deformed,
we ask which components remain intact.
From this perspective, we view deformations not as algebras generated
over a base field or commutative subring, but instead as 
algebras generated
over a preserved (often noncommutative) subalgebra that survives
deformation.

This shift in viewpoint reveals that {\em twisted tensor product algebras} and
their deformations arise not as isolated constructions, but as natural
and ubiquitous mechanisms for assembling noncommutative algebras.
A remarkably broad class of
algebras may be described naturally as twisted tensor products or
deformations thereof.
Viewing these common algebras
through this wider prism yields a unified framework for
establishing PBW theorems, studying deformations,
and classifying associative noncommutative
multiplications, while avoiding many obstacles that emerge in
nonsemisimple and infinite-dimensional contexts.
For example, the order of an acting group may divide the
characteristic of the underlying field, or some symmetry
might be reflected by an infinite-dimensional, nonsemisimple Hopf
algebra whose action is deformed.

\vspace{2ex}

\subsection*{Twisted tensor product algebras}
An algebra $A$ is a {\em twisted tensor product}
whenever it may be written as the tensor product
of two subalgebras:
$A\cong S\ot H$
as a vector space, for 
subalgebras $S$ and $H$ of $A$,
and with some (typically noncommutative) algebraic structure.
We may record this structure with a
map $\tau: H\ot S \rightarrow S\ot H$ and
write $A=S\ott H$.
Algebras exhibiting  some canonical form for writing elements
on the left or right
often fall into the large class 
of twisted tensor product algebras, 
for example, via a noncommutative Groebner basis
or Bergman's Diamond Lemma, i.e.,
the Shirshov–Bokut Theorem
(see~\cite{SW-PBW-Theorems}, for example).

Special cases of twisted tensor products include
group algebras of groups with exact factorizations,
(supersolvable)
universal enveloping algebras and their quantum versions,
quantum groups with triangular decompositions,
and quantum Schubert cell algebras.
Quantum complete intersections,
Jordan planes and their generalizations, 
and some Sridharan enveloping algebras
and Sklyanin 
algebras provide other examples.
Weyl algebras and generalizations, quantum/skew versions of polynomial rings, and
Ore extensions
more generally also fall into the class of
twisted tensor products, 
as well as
braided tensor products defined by $R$-matrices.
Skew group algebras,
smash products with Hopf algebras, and 
semidirect and crossed products
are also described naturally as twisted tensor products.

Various deformations of twisted tensor products
play 
important roles in representation theory especially.
Examples include
graded affine Hecke algebras~\cite{Lusztig88,Lusztig89} and  
symplectic reflection algebras~\cite{Drinfeld,EG}.
In these cases, 
$\Ho$ is the group ring of a finite group $G$ and $S$ is a polynomial
ring (a Koszul algebra).
These are all strong PBW deformations of a twisted tensor product,
studied originally
in the case when the characteristic $\text{char } k$ of the underlying
field does not divide $|G|$, an assumption we do not make here.
Some other examples in the literature, including other choices of
algebras $\Ho$ and $S$, may be found
in~\cite{EGG05,FlakeSahi,GK07,Khare,KT10,LSS,RamShepler,SW-Koszul,SW-DefThyHopfActions,WW}.

\vspace{2ex}

%%%%%%%%%%%%%%%%%%%%%%%%
\subsection*{Deformations}
Two contrasting approaches  
to deforming the multiplicative  
structure of an algebra $A$ have proven fruitful,
but with distinct advantages and
disadvantages.
On one hand,
{\em PBW deformations} are filtered algebras typically
presented with generators and relations which break some
symmetry of $A$.
The PBW deformation is isomorphic to the original algebra $A$ 
as a vector space, but with a new multiplicative structure.
The PBW property is essentially an assertion that the given choice of generating
relations completely determines the associated graded algebra.
PBW deformations embrace concrete descriptions, with mathematical
arguments often arising from explicit calculations.

On the other hand,
{\em graded deformations}
are controlled by
multiplication maps, with Hochschild cohomology
governing obstructions to the
associativity law: no convenient presentation
in terms of generators and
relations is apparent.
By setting the deformation parameter $t$ equal to a scalar  $c$,
we obtain a fiber $A_t|_{t=c}$ of
a graded deformation
$A_t$:
this fiber is also isomorphic to $A$ as a $k$-vector space but
with a new multiplicative structure.  
Abstract arguments from cohomology prove powerful in theory,
but
less helpful in practice, as explicit calculations may be
unenlightening and 
prohibitive.

We exploit the advantages of these two different approaches
simultaneously using chain maps
between resolutions.
In \cite{TTP-AWEZ} and \cite{SW-DefThyHopfActions},
we described the set of all graded deformations and PBW deformations
of twisted tensor products $S\ott H= S\# H$ for $S$ a Koszul algebra
and a Hopf algebra $H$ which is preserved
under the deformation.
Here we replace the Hopf action by a twisting 
map $\tau:H\ot S\to S\ot H$ for an arbitrary algebra $H$.
No coproduct or antipode on $H$ is required.
We give necessary and sufficient PBW conditions allowing both
the Koszul relations and the twisting relations to deform,
while preserving $H$.

\vspace{2ex}

\subsection*{Overview of results}
We first connect PBW deformations to fibers of graded deformations.
We consider any algebra $H$ and a connected graded algebra $S$
and assume the grading on $S$ is preserved
in any twisted tensor product
$S\ott H$.
We summarize \cref{PBW-iff-deformation}:
%%%%%%%%%%%%%%%%%%%%%%%%%%%%
\begin{thm}
  For any twisted tensor product algebra $S\ott H$,
  \begin{itemize}
     \setlength{\itemsep}{1ex} 
     \item
       every fiber
of a graded deformation of $\ttp$ is isomorphic 
to a strong PBW deformation of $\ttp$ as a filtered algebra, and
     \item 
  every strong PBW deformation of $\ttp$ is isomorphic to a fiber of some 
   graded deformation of $\ttp$ as a filtered algebra.
      \end{itemize}
\end{thm}

We next focus on the case when $S$ is a graded Koszul algebra
and describe
PBW deformations of a twisted tensor product $\ttp$ 
for any algebra $H$.
We consider quotient algebras
$\chabl$ (see \cref{eqn:Hlab})
of the free algebra generated by $H$ and the generating space $V$ of
the Koszul algebra $S$ depending on three parameters
\[
  \alpha: \R\longrightarrow H\ot V\ot H , \ \ \
   \beta: \R \longrightarrow H , \ \ \
   \text{ and }
   \lambda: \R'\longrightarrow H
   \, ,
 \]
 for $\R$ the (quadratic) Koszul relations and $\R'$
 the twisting relations defining the multiplication
 in $S\ott H$.
  We summarize \cref{hom-condns} and \cref{SixConditions}
 giving both homological and also PBW conditions for
 deformations that preserve $H$.
      %%%%%%%%%%%%%
\begin{thm}
Let $B$ be a filtered algebra.
Let $A = S\ott H$ be a twisted tensor product of a 
Koszul algebra $S$ with another algebra $H$.
The following are equivalent:
\begin{itemize}
\item[(i)] \ $B$ 
  is a strong PBW deformation of $A$;
\item[(ii)] \rule{0ex}{3ex}
$B \cong \chabl$
for some parameter functions $\alpha,\beta,\lambda$ for which
  \begin{itemize}
    \item[(a)]\ \ $d^*(\alpha+\lambda) = 0$,  \rule[0ex]{0ex}{2.5ex}
    \item[(b)]\ \ $[\alpha+\lambda,\ \alpha + \lambda]=2d^*\beta$,
    \item[(c)]\ \ $[\lambda + \alpha,\ \beta]= 0$
      \rule[-1.5ex]{0ex}{2ex}
    \end{itemize}
  as cochains on the $A$-bimodule resolution $K_S\ott \BB_H$ of $A$;
\item[(iii)] \rule{0ex}{3ex}
$B \cong \chabl$ for some parameter functions $\alpha,\beta,\lambda$
for which
\vspace{.5ex}
\begin{itemize}
\item[$(1)$] $1\ot\lambda - \lambda (m\ot 1) + (\lambda\ot 1)(1\ot\tau) = 0$,
  \item[$(2)$]
  $\lambda (\lambda\ot 1) - (\lambda\ot 1)(1\ot\alpha)
    =     (1\ot\beta) - (\beta\ot 1)(1\ot \tau)(\tau\ot 1)$,
  \item[$(3)$] $(1\ot \alpha) - (\alpha\ot 1)(1\ot\tau)(\tau\ot 1)
  = (\lambda\ot 1)   + (1\ot\lambda)(\tau\ot 1)$,
       \item[$(4)$]
       $(\alpha\ot 1)\big((1\ot\tau)(\alpha\ot 1) - (1\ot \alpha)\big)
       + (1\ot \lambda)(\alpha\ot 1)
       = 1\ot\beta - \beta\ot 1$,
  \item[$(5)$] $(\beta\ot 1)\big((1\ot\tau)(\alpha\ot 1) - (1\ot\alpha)\big)
    = -\lambda (\beta\ot 1)$,
    \item[(6)] $\alpha\ot 1 - 1\ot\alpha =0$,
    \end{itemize}
    \vspace{.5ex}
after application of the multiplication map
    $T_k(A)\rightarrow A$.
\end{itemize}
  \end{thm}
      %%%%%%%%%%%%%
  Here, $m$ denotes multiplication on $A$,
  we simplify the codomain of $\alpha$ via \cref{ReplaceAlpha},
the $A$-bimodule resolution $X=K_S\ott \BB_H$ of $A$ is
the twisted tensor product resolution
obtained by combining the Koszul resolution $K_S$ of $S$
 with the reduced bar resolution $\BB_H$ of $H$,
 and $\alpha$, $\beta$, $\lambda$ are extended to cochains on $X$ in
 a straightforward way.

  \cref{WhichCocyclesLift} then answers 
the {\em fundamental lifting problem} in deformation theory
for twisted tensor products involving the symmetry of a Koszul algebra, abbreviated
here:

  %%%%%%%%%%%%%%%%%%%%%%%%%%%%
  \begin{cor}
    Let $\mu$ be a Hochschild $2$-cocycle on $\ttp$
    of internal degree $-1$.
    Then $\mu$ 
      lifts to a graded deformation of $\ttp$ if and only if there are
      functions $\alpha$, $\beta$, $\lambda$ satisfying
     the conditions of the last theorem for which 
     $$
     \begin{aligned}
      \mu(r) = \alpha(r)
      \quad\text{ and }\quad
      \mu\big(h\ot v - \tau(h\ot v)\big)
      = \lambda\big(h\ot v\ot 1_H -1_H\ot \tau(h\ot v)\big)
\end{aligned}
$$
for all $r$ in $\R$, $h$ in $H$, and $v$ in $V$.
\end{cor}

\vspace{2ex} 

\subsection*{Applications}
There are many classes of examples
to which our results apply, and we briefly mention here just a few of them.
In some of these settings, special cases of our 
current results were obtained and applied previously
to classify PBW deformations of specific types or
to obtain theoretical information.
For example, deformations of groups and Hopf algebras acting
on Koszul algebras were considered 
in~\cite{CBH98,EG,Flake19,FlakeSahi,GK07,KT10,Lusztig89,RamShepler,SW-Koszul,SW-DefThyHopfActions,Tsy,WW}.
In related investigations, Khare worked with
cocommutative algebras~\cite{Khare}, generalizing
Hopf algebras acting on polynomial rings.  
Over our ground field, our results recover the cases of his
PBW theorem with finite-dimensional $V$ for which the
associated twisting map is bijective.
Our results thus unify the preceding PBW criteria within
this common setting.
In other settings, our deformation theoretic results provide a new
approach not yet taken.

%As special cases, we consider graded skew Clifford algebras
%in \cref{GSCA}
%and double Ore extensions in \cref{DOE}.
%Clifford algebras are precisely the PBW deformations of exterior 
%algebras, see \cite{CassidyVancliff2019},
%and we explore settings when graded Clifford algebras
%and their skew versions give PBW deformations and fibers of graded
%deformations of twisted tensor
%products.

We apply the PBW criterion to graded skew Clifford algebras
in \cref{GSCA}
and double Ore extensions  in \cref{DOE}.
Clifford algebras are precisely the PBW deformations of exterior 
algebras, see \cite{CassidyVancliff2019}.
Under natural Hilbert series hypotheses,
we realize graded skew Clifford algebras as strong PBW
deformations of twisted tensor products of skew exterior
algebras with the subalgebras generated by their normalizing sequences.
We also characterize double Ore extensions as strong PBW
deformations and fibers of graded deformations in
\cref{thm:doubleOre}.

%In all, there is potentially more mileage to be gained by applying 
%the most general versions of our current results.

%Another example for Hopf algebras acting:
%Take the  $q$-deformation of the {\em Sergeev algebra}
%$\text{Cliff}(N) \rtimes \mathfrak{S}_N$,
%    the semi-direct product of a Clifford algebra and a symmetric
%    group
%    acting upon it, see Olshanski, Letter Math Phys, 1992.

\vspace{2ex}

%%%%%%%%%%%%%%%%%%%%%%%%%%%%%%%%%%%%%%%%%
\subsection*{Outline}
In \cref{sec:TTPA},
we view twisted tensor products as quotient algebras.
We compare general PBW deformations
to (fibers of) graded deformations in
\cref{sec:deformations}.
We turn to 
twisted tensor products with one component
a Koszul algebra in \cref{sec:spr},  
and describe
chain maps between
resolutions.
\cref{sec:ParametersToCochains}
 gives 
homological conditions for graded deformations
and explicit 
PBW conditions.
We provide applications to
graded skew Clifford algebras in
\cref{GSCA}
and to double Ore extensions in
\cref{DOE}.

\vspace{2ex}

%%%%%%%%%%%%%%%%%%%%%%%%%%%%%%%
\subsection*{Notation and Conventions}
Throughout we work over an arbitrary field $k$ of characteristic not~2. 
All tensor products are taken over $k$ unless indicated otherwise,
$\otimes = \otimes_k$, 
and all algebras are associative $k$-algebras.
By graded or filtered algebra, we mean $\NN$-graded or $\NN$-filtered, respectively; 
that is, an algebra $B$ is graded if 
$B=\bigoplus_{i\geq 0} B_i$ with $B_iB_j\subseteq B_{i+j}$ for all $i,j$, 
and $B$ is filtered if $B = \sum_{i\geq 0} B_i$ with 
$B_{i-1}\subseteq B_i$ for all $i$ and $B_iB_j\subseteq B_{i+j}$ for all $i,j$. 
Throughout, $H$ is an ungraded algebra which we regard as trivially graded
with all elements of degree $0$.
We assume the grading on a graded algebra $S$ is preserved
in any twisted tensor product $S\ott H$,
i.e., $\tau$ is graded.

\vspace{2ex}

\subsection*{Methodology}
No substantial use was made of Artificial Intelligence or other
mathematical software in creating the results of this article.

%%%%%%%%%%%%%%%%%%%%%%%%%%%%%%%%%%%%%%%%
%%%%%%%%%%%%%%%%%%%%%%%%%%%%%%%%%%%%%%%%
%%%%%%%%%%%%%%%%%%%%%%%%%%%%%%%%%%%%%%%%
\section{Twisted tensor products}\label{sec:TTPA}
We explain here how to view twisted tensor products
as quotient algebras given in terms of generators and relations
that we will later deform.

\vspace{2ex}

\subsection*{Twisted tensor product algebras}
We recall twisted tensor product algebras 
from~\cite[Proposition/Definition~2.3]{CSV}.
Let $S$ and $\Ho$ be two algebras over the field $k$.
A {\em twisted tensor product algebra} of $S$ and $\Ho$ is an algebra
$A$ containing isomorphic copies of $S$ and $\Ho$ as unital
subalgebras for which multiplication induces a $k$-vector space
isomorphism $S\ot \Ho\cong A$.
We identify $S$ and $\Ho$ with their images in $A$.
We assume throughout that multiplication also induces a
$k$-vector space isomorphism $\Ho\ot S\cong A$,
so that multiplication is defined 
via a bijective map $\tau$.

Specifically,
if $A$ is a twisted tensor product with isomorphisms
$f: S\ot H \rightarrow A$
and $g: H\ot S
\rightarrow A$ given by multiplication, then
we may identify $A$ with $S\ot H$ as a $k$-vector space
with
multiplication defined via the
bijective $k$-linear map, termed the {\em twisting map} of $A$,
$$
\tau=f^{-1}\ g:
H\ot S
\longrightarrow S\ot H
\, .
$$
Here, multiplication on the twisted tensor product is then
\begin{equation*}
    (m^{}_{S}\ot m^{}_{\Ho}) (1_{S}\ot \tau\ot 1_{\Ho}):
(S\ot H) \ot (S \ot H) \longrightarrow S \ot H
\, ,
\end{equation*}
where  
$m_S$ and $m_H$ denote multiplication on $S$ and $H$,
i.e.,
\begin{equation}
  \label{TwistedMultiplication}
(s\ot h)(s'\ot h')=s\, \tau(h\ot s') \, h'
\qquad\text{ for }
h,h'\in H, \ s,s' \in S
\end{equation}
using the canonical left action of $S$ and right action of $H$ on
$S\ot H$.
We write $A=S\ott H$ for the twisted tensor product.

Note that twisting preserves the identities and multiplication maps of $H$ and $S$:
\begin{equation}
  \label{TwistingIdentity}
\tau(h\ot 1_S) = 1_S\ot h  \ \mbox{ and } \ 
\tau(1_{\Ho}\ot s) = s\ot 1_{\Ho}  
\qquad \text
{for all }h\in \Ho \text{ and }s\in S
\end{equation}
and
\begin{equation}
\label{eqn:taumm}
  \tau \, (m^{}_{\Ho} \ot m^{}_{S})
  = 
(m^{}_{S} \ot m^{}_{\Ho}) \, (1 \ot \tau \ot 1) 
\, (\tau \otimes \tau) \, (1 \ot \tau \ot 1)
\, 
\end{equation}
as maps $\Ho\ot \Ho\ot S\ot S \rightarrow S\ot\Ho$.
This means that $\tau$ essentially commutes
with the multiplication in $H$ and in $S$.

Conversely, any bijective $k$-linear map $\tau: H\ot S \rightarrow S\ot
H$ satisfying \cref{TwistingIdentity,eqn:taumm}
imbues $S\ot H$ with the structure of a twisted tensor product algebra
$S\ott H$
via \cref{TwistedMultiplication}.

Many algebras can be seen to be twisted tensor product algebras, for example 
Ore extensions, smash products with Hopf algebras,
$2$-cocycle twists of Hopf algebras, and algebras twisted by
bicharacters on grading groups
as well as various algebras having triangular decompositions
(such as universal enveloping algebras). 
See Conner and Goetz~\cite{ConnerGoetz} for a thorough treatment
and more examples. 
Our main results later are for the case that $S$ is a graded Koszul algebra,
but
we first consider the more general setting when $S$ is merely graded.

\vspace{2ex}

\subsection*{Twisting graded algebras}
Assume $S$ is a graded algebra finitely generated in degree $1$
with the field $k$ as the $0$-degree component.
Thus we may write
\begin{equation}\label{quad-relns}
  S = T_k(V)/I
\end{equation}
for some finite dimensional vector space $V$ and
some ideal of relations $I\subset T_k(V)$
with $I\cap V=0$.

We assume throughout that the grading on $S$ is preserved in any twisted tensor product $S\ott H$, 
i.e., $\tau$ respects the grading on $S$.
This means that
$\tau: \Ho\ot S \rightarrow S\ot \Ho$
is
a {\em graded twisting map},
i.e.,
$$\tau(H\ot S_i)\subset S_i\ot H
\qquad\text{ for all } i\geq 0$$
where $S_i$ is the $i$-th graded component of $S$
and we regard $H$  
as trivially graded ($\deg h = 0$ for all  $h$ in $H$).

\vspace{2ex}

\subsection*{Reduced spaces}
We identify $\bar S = S/k1_S$ with the subspace $\bigoplus_{i\geq 1}
S_i$
of $S$ generated by the positively
graded elements and identify
$\bar H=H/k1_H$ with a subspace of $H$
by choosing a 
section of the vector space projection map
$H \twoheadrightarrow H/ k 1_H$,
so that
$$S= \bar S \oplus k1_S
\text{ and }
H= \bar H \oplus k1_H
\quad\text{ as }
k \text{-vector spaces.}
$$

\vspace{1ex}

\subsection*{Twisted tensor products as quotients}
We fix a twisted tensor product $S\ott H$
and explain how to view $\ttp$ as a quotient of a tensor algebra
over $\Ho$.
Consider the free $\Ho$-bimodule $\Ho\ot V\ot \Ho$ on which $\Ho$
acts by multiplication on the leftmost and rightmost tensor factors.
Define the subspace of
{\em twisting relations} by
\begin{equation}\label{twisting-relns-all}
  \begin{aligned}
  \R'
  &= \Span_k \{ h\ot v\ot 1_H - 1_H\ot \tau(h\ot v)  : 
  h\in \Ho, v\in V  \}
  \\
 & \subset \Ho\ot V\ot \Ho  .
  % \qquad\text{ (smash relations)}
  \end{aligned}
\end{equation}
 We may rewrite $\R'$ using only elements from $\bar \Ho\subset \Ho$
since  $\tau(1_{\Ho}\ot v) = v\ot 1_{\Ho}$ for $v$ in
$V$:
\begin{equation}\label{twisting-relns}
  \begin{aligned}
    \R'
    &= \Span_k \{ h\ot v\ot 1_H - 1_H\ot \tau(h\ot v)  : 
    h\in \bar{\Ho}, v\in V  \}
    &
\text{ (twisting relations)}  
    \\
    &\subset \Ho\ot V\ot \Ho
    \, .
 \end{aligned}
\end{equation}
 
We identify the ideal of relations $I\subset T_k(V)$
defining the graded  algebra $S$
with a subspace of the tensor algebra $T_{\Ho}(\Ho\ot V \ot \Ho)$
in the obvious way, i.e., 
by identifying $V$ with $k1_H\ot V \ot k1_H$
and extending
to an identification of $V^{\ot n}$ with
$(k1_\Ho \ot V \ot k1_\Ho)^{\ot_{\Ho}\, n}$.

We also  extend the twisting map $\tau: H\ot S \rightarrow S\ot H$
iteratively in the canonical way to 
$$\hat \tau :\Ho\ot T_k(V)\longrightarrow T_k(V)\ot \Ho \ , $$
defined on $\Ho\ot V^{\ot n}$ by
\begin{equation}\label{IteratedTwisting}
  \hat{\tau} = (1\ot \cdots\ot 1\ot \tau)\cdots(1\ot \tau \ot 1\ot \cdots\ot 1) 
  (\tau \ot1\ot \cdots 1):
  \Ho\ot V^{\ot n} \longrightarrow V^{\ot n}\ot H 
\,  
\end{equation}
for $V$ identified with a subspace of $S$, i.e., for $v$ in $V$ identified with
the coset $v+I$ in $S$.

\vspace{2ex}

\begin{remark}
  \label{TwistingPreservesRelations}
  {\em 
Iterated twisting by the graded twisting map $\tau$
  preserves the ideal of relations $I$ defining the graded algebra
$S=T_k(V)/I$:
$$
\hat\tau(\Ho\ot I)\subset I \ot \Ho
\, .
$$
Indeed, 
as $\tau$ commutes with the multiplication in $S$,
we obtain a commutative diagram

\vspace{1ex}

$$
\begin{tikzcd}
  H\ot T_k(V) 
  \arrow{r}{\hat\tau}
  \arrow[swap]{d}{1\ot \pi_S}
  & T_k(V)\ot H 
  \arrow{d}{\pi_S\ot 1} \\%
  H\ot S  \arrow[swap]{r}{\tau}
  & S\ot H 
\end{tikzcd}
\quad\text{ which restricts to }\quad
\begin{tikzcd}
  H\ot I
  \arrow{r}{\hat\tau}
  \arrow[swap]{d}{1\ot \pi_S}
  & T_k(V)\ot H 
  \arrow{d}{\pi_S\ot 1} \\%
  H\ot 0  \arrow[swap]{r}{\tau}
  & 0\ot H 
\end{tikzcd}
$$

\vspace{1ex}

\noindent
for quotient map $\pi_S: T_k(V)\rightarrow S$
and
$\hat\tau(H\ot I)\subset \ker (\pi_S\ot 1)
%= (\ker\pi_S \ot H) + (T_k(V)\ot \ker 1)
=I \ot H\
$.
}% end emph
\end{remark}

\vspace{2ex}

We adapt constructions of \cite{SW-DefThyHopfActions}
to the setting of twisted tensor products of finitely generated graded
algebras:
%%%%%%%%%%%%%%%%%%%%%%%%%%%5
\begin{lemma}
  \label{RewritingTwistedProduct}
There is an isomorphism of graded algebras
\begin{equation}
  \ttp \ \cong\ T_{\! _{\Ho}}(\Ho\ot V\ot \Ho)/(I\cup \R')
  \, . 
\end{equation}

\vspace{.5ex}

\end{lemma}
%%%%%%%%%%%%%%%%%%%%%%%%%%
\begin{proof}
  Let $W=H\ot V \ot H$.
  For clarity, we reserve the notation $I$ for the ideal of $T_k(V)$ and
  temporarily write $J$ for the subspace of $T_H(W)$
  defined by $I$ under the identification 
  $V \cong k1_H\ot V \ot k1_H \subset W$
  so that $(J\cup \R')$ is the ideal of $T_H(W)$
in the statement.

First notice that
$\hat\tau:H\ot T_k(V)\rightarrow T_k(V)\ot H$
is a twisting map
(it is bijective since $\tau$ is bijective
and it respects the multiplication in $T_k(V)$ by construction).
By \cref{TwistingPreservesRelations},
$\hat\tau(H\ot I)\subseteq I\ot H$.
The inverse diagram gives
$\hat\tau^{-1}(I\ot H)\subseteq H\ot I$,
so $\hat\tau(H\ot I)=I\ot H$.
We consider the twisted tensor product algebra
$T_k(V)\ot_{\hat\tau}H$ and its two-sided ideal
$I\ot_{\hat\tau}H$ generated by $I\ot k1_H$.
  
Using the relations $\R'$, we may move
tensor factors from $H$
across those from $V$ via iterated twisting
when working in $T_H(W)/(\R')$,
and, as $\tau$ is bijective, 
$$
k1_H\ot V \ot H 
\equiv H\ot V\ot H 
\equiv H\ot V \ot k1_H
\text{ modulo } (\R')
\, .
$$
 Thus in $T_H(W)/(\R')$,
 every element has a unique representative in which only the last tensor
 component of each summand contains a nonidentity element of $H$:
$$\begin{aligned}
  W^{\ot_{\Ho} n}
  \equiv (H\ot V\ot H) ^{\ot_{\Ho} n}
  & \equiv 
(k1_H\ot V\ot k1_H)^{\ot (n-1)}
\ot_H (k1_H\ot V\ot H)
\text{ mod } (\R')
\, .
\end{aligned}
$$
As $\tau$ is graded,
one may verify these unique representatives
give rise to an isomorphism
of graded algebras
$$ T_H(W)/(\R')
\ \cong \
T_k(V) \ot_{\hat\tau} H
\, .
$$
Under this isomorphism,
the ideal $(J\cup \R')/(\R')$ of $T_H(W)/(\R')$
is sent onto the ideal 
$I\ot_{\hat\tau} H$ of $T_k(V) \ot_{\hat\tau} H$.
Thus, as graded algebras,
$$\begin{aligned}
  T_H(W)/(J\cup \R')
 & \ \cong\
  \big( T_H(W)/(\R') \big)
  \big/
  \big( (J\cup \R')/(\R') \big)
  \\
  & \ \cong\
  \big( T_k(V)\ot_{\hat\tau} H \big) /\big( I \ot_{\hat\tau} H \big)
  \ \cong\
  T_k(V)/I \ott H
  \ = \ S \ott H
  \, .
\end{aligned}$$
For the last isomorphism, we used the fact that $\tau$ is given in terms of $\hat\tau$
and projection to $S\ot H$, i.e., for any $v_i$ in $V$ and $h$ in $H$,
$\tau(h\ot (v_1\ot\cdots\ot v_n+I))$
is just $\hat\tau( h\ot (v_1\ot\cdots\ot v_n)) $
followed by projection $T_k(V)\ot H \rightarrow T_k(V)/I\ot H$.
 \end{proof}

%%%%%%%%%%%%%%%%%%%%%%%%%%%%%%%%%%%%%%%%%%%%%%%%%%%%%%%%%%%%%%%%
%%%%%%%%%%%%%%%%%%%%%%%%%%%%%%%%%%%%%%%%%%%%%%%%%%%%%%%%%%%%%%%%

 \vspace{2ex}
 
%%%%%%%%%%%%%%%%%%%%%%%%%%%%%%%%%%%%%%%%%%%%%%%%%%%%%%%%%%%%%%%%%%
%%%%%%%%%%%%%%%%%%%%%%%%%%%%%%%%%%%%%%%%%%%%%%%%%%%%%
%%%%%%%%%%%%%%%%%%%%%%%%%%%%%%%%%%%%%%%%%%%%%%%%%%%%%
%%%%%%%%%%%%%%%%%%%%%%%%%%%%%%%%%%%%%%%%%%%%%%%%%%%%%
\section{PBW deformations}
\label{sec:deformations}

We connect graded deformations to PBW deformations
and vice versa in this section.

\vspace{2ex}

\subsection*{Deformations}
A {\em deformation} of an algebra $\sA$ over $k[t]$
for a parameter $t$
is a $k[t]$-algebra $\sA_t$ 
for which there is a $k[t]$-module isomorphism $\sA_t\cong \sA\ot k[t]$ 
and a $k$-algebra isomorphism $\sA_t/t\sA_t \cong \sA$.
A {\em fiber} of such a deformation $\sA_t$ is an algebra $\sA_t|_{t=c}$ 
for a choice of scalar $c\in k$.
We call $\sA_t$ a {\em graded deformation} if in addition 
$\sA$ and $\sA_t$ are graded algebras with $\deg t=1$
and the above isomorphisms preserve the gradings. 

We write the $k[t]$-bilinear multiplication on a deformation $\sA_t$ as
$$
a\star a' = \mu_0(a\ot a') +
\mu_1(a\ot a')t + \mu_2(a\ot a')t^2 + \ldots 
\qquad\text{ for all } a,a'\in \sA , 
$$
where $\mu_0=m$ is multiplication on $\sA$
and each $\mu_i:\sA\ot \sA\rightarrow \sA$ is $k$-linear.
We assume that the multiplicative
identity $1_{\sA}$ of $\sA$ is also the multiplicative identity of $\sA_t$.
Then $\mu_1$ may be identified with a 
Hochschild 2-cocycle on the {\em bar resolution}
\begin{equation}
  \label{DeformationMultiplication}
\begin{aligned}
  (\B_{\sA})\sd\, :\ \ 
  & \cdots \longrightarrow (\B_{\sA})_2 \longrightarrow (\B_{\sA})_1 \longrightarrow \sA\ot
  \sA
  \xrightarrow{\ \ m\ \ } 
\sA \longrightarrow 0 
\end{aligned}
\end{equation}
with $(\B_{\sA})_n = A^{\ot (n+2)}$.
Here, the Hochschild cohomology is $\HH^{\bullet}(A)
=\Ext^{\bullet}_{A\ot A^{\text{op}}}(A,A)$.
This identification invokes the canonical isomorphism 
\[
  \Hom_{\sA^e}((\B_{\sA})_n, \sA)
  \ \cong\
  \Hom_k(\sA^{\ot n}, \sA) , 
\]
where $A^e = A\ot A^{\op}$ (the enveloping algebra of $A$) and 
the differential on (\ref{DeformationMultiplication}) is given by
\begin{equation}\label{eqn:bar-diff}
  a_0\ot\cdots \ot a_{n+1}
  \mapsto \sum_{i=0}^{n} (-1)^i  a_0\ot\cdots\ot a_{i-1}\ot a_ia_{i+1}\ot a_{i+2} \cdots
   \ot a_{n+1} \, .
\end{equation}
We will also make use of the {\em reduced bar resolution} $\BB_{\sA}$ with
$(\BB_{\sA})_n = \sA\ot \bar{\sA}^{\ot n} \ot \sA$
for $\bar \sA=\sA/k1_{\sA}$ 
and differential induced by~\cref{eqn:bar-diff}
(using restriction and projection $\BB_A\longleftrightarrow \B_A$)
upon identification of 
$\bar \sA$ with a vector subspace of $\sA$ under 
a choice of section of the projection
$\sA\twoheadrightarrow \sA/k1_{\sA}$,
so that $A=\bar A\oplus k1_A$.

\vspace{2ex}

%%%%%%%%%%%%%%%%%
\subsection*{Associated graded algebras}
If $B$ is a filtered algebra with 
$i$-th filtered component $B_i$, recall that 
the {\em associated graded algebra} is 
\begin{equation}\label{AssGrDefn}
  \gr B = \oplus_{i\geq 0}\, B_i /B_{i-1}
  \qquad\qquad\qquad \text{({\em associated graded of $\BBB$})}
\, 
\end{equation}
with $B_{-1}=0$, a graded algebra with $i$-th graded component $B_i/B_{i-1}$. 

\vspace{2ex}

%%%%%%%%%%%%%%%%%
\subsection*{PBW deformations}
We next recall some terminology and results  on PBW deformations
from~\cite{SW-DefThyHopfActions}.
We fix an algebra $\Ho$ and an $\Ho$-bimodule $W$.
(For our main results later,
we will take $W = \Ho\ot V\ot \Ho$ as in the previous section.)
We regard $\Ho$ and $W$ as graded with all elements of $\Ho$ in degree
$0$ and all elements of $W$ in degree $1$.
The tensor algebra $T_{\Ho}(W)$ is  graded and filtered
with $i$-th degree graded component $W^{\ot_{\!\Ho} i}$
and $i$-th degree filtered component
$\mathcal{F}_i(T_{\! _{\Ho}}(W))=\oplus_{j=0}^i \ W^{\ot_{\!\Ho} j}\,
$.

For any $k$-subspace $\PP\subset T_{\Ho}(W)$ of {\em filtered
  relations}
with $\PP\cap {\Ho} = \{0\}$,
the quotient
$$ \BBB=T_{\! _{\Ho}}(W)/(\PP)\, $$
is a filtered algebra with filtration induced by that on $T_{\Ho}(W)$.
Let
$$
\RR = \LH[\PP] = \{ \LH[p]: 0\neq p \in \PP\}
$$
be the set of leading homogeneous parts of the elements of $\PP$,
so $\LH[\sum_{i=0}^n p_i]=p_n$
for $p_i$ homogeneous of degree $i$ with $p_n\neq 0$.
We compare the
associated graded algebra $\gr B$ of $\BBB$ (see \cref{AssGrDefn})
to the
{\em homogeneous version} of $\BBB$
with respect to $\PP$,
\begin{equation}\label{eqn:hvB}
 \hphantom{xxxx}
A\  \ = \ \ T_{\! _{\Ho}}(W)/(\RR)
\qquad\qquad\qquad \text{({\em homogeneous version of $\BBB$}).}
\end{equation}

\vspace{2ex}

\begin{definition}\label{defn:strongPBW}
  {\em 
    We say a filtered algebra $\BBB=T_{\! _{\Ho}}(W)/(\PP)\, $
    is a {\em PBW deformation}
    (over $H$)
    of its homogeneous version $A$ with respect to
    the choice of generating relations $\PP$
    when
    $$
    \gr B\ \cong \ A
    \quad\text{ as graded algebras.}
    $$
We say $B$ is a  {\em strong PBW deformation} of $A$
(over $H$)
when in addition an isomorphism $\gr B \cong A$ 
is given by the 
canonical $H$-bimodule graded algebra epimorphism 
(see \cite{SW-DefThyHopfActions}) 
\begin{equation}
  \label{Epimorphism}
A 
\longrightarrow 
\gr \BBB\, 
\, 
\end{equation}
that preserves coset representatives, i.e., takes each coset with
representative of filtered degree $n$
to the coset 
with the same representative
in the $n$-th graded piece.
}% end emph
\end{definition}

\vspace{2ex}

Note that the PBW property depends on the choice of generators
for the ideal of relations, see \cite[Example 4.1]{SW-PBW-Theorems}.
  
\vspace{2ex}

\begin{remark}\label{HomogenizedVersion}
  {\em
If a filtered algebra 
   $\BBB=T_{\!\Ho}(W)/(\PP)$
   is a strong PBW deformation of an algebra $A$,
   then the homogenized algebra
   $\BBB_t= T_{\!\Ho}(W)[t]/(\PP_t)$
 for
   $$\PP_t=\big\{ \sum_{i} p_i \, t^{d-i}:
   \sum_{i} p_i \in \PP \text{ of } \deg d \text{ with } p_i \text{ homogeneous of degree } i \big\}
     $$
     is a graded deformation of $A$ for $t$ in degree $1$ whose fiber 
at $t=1$ is $\BBB$.
}
\end{remark}

\vspace{2ex}

%%%%%%%%%%%%%%%%%%%%%%%%%%%%%%%%%%%%%%%%%%%% 
\subsection*{PBW deformations of twisted tensor products}
Now take a graded
algebra $$S=T_k(V)/I$$ generated by a finite dimensional
vector space $V$ in degree $1$ and ideal of relations $I$ with $I\cap
V = 0$.
We consider a twisted tensor product $S\ott H$.
Recall that we assume throughout that the grading on $S$ 
is preserved in any twisted tensor product;
in particular, here we take $H$ to be trivially graded and 
$\tau:H\ot S \longrightarrow S \ot H
$
to be a graded map. 

We apply the above notion of PBW deformation
to
$\ttp$ by viewing this algebra as a quotient of the 
tensor algebra over $H$ generated by the 
$H$-bimodule 
$H\ot V \ot H$ as in \cref{RewritingTwistedProduct}. 
We first verify that any filtered algebra with associated graded
algebra $S\ott H$ (see \cref{AssGrDefn}) may also be written as a quotient
of this tensor algebra.

%%%%%%%%%%%%%
\begin{lemma}
  \label{FilteredAlgAsQuotients}
If a filtered algebra $B$ has associated graded algebra
$$
\gr B \ \cong \ S\ott H
%\quad\text{ as graded algebras}
\, ,
$$
then $B$ is isomorphic to a quotient of 
$T_H(H\ot V \ot H)$ as a filtered algebra.
\end{lemma}

\begin{proof}
  Suppose $\phi: S\ott H \rightarrow \gr B$ is a graded algebra isomorphism.
  Then the $0$-th graded component
  of $S\ott H$ is
  $$H \cong k1_S\ot H \cong \phi(H) = (\gr B)_0 = B_0
  \, .
  $$
  Let $v_1, \ldots, v_n$ be a $k$-basis of $V$
  and fix elements $z_i$ in the first filtered component $B_1$
  of $B$ with $\phi( (v_i+I) \ot 1_H) = z_i + B_0$.
By induction on filtered degree, the elements
$z_1, \ldots, z_n$ together with $B_0\cong H$ generate $B$
as an algebra.
Therefore, there is a surjective algebra homomorphism
      $T_H(H\ot V \ot H) \rightarrow B$
      that maps generators $1_H\ot v_i \ot 1_H$ to $z_i$ and $h$ to
      $\phi(h)$.
\end{proof}

We now rephrase \cref{defn:strongPBW} in a more specialized setting 
for our purposes.

\vspace{2ex}

%%%%%%%%%%%%%%%%%
\begin{definition}\label{PBWdefn}
  {\em
      A filtered algebra $B$
       is a {\em PBW deformation} of $S\ott H$ (over
$H$)
if
$$
\gr B\ \cong \ S\ott H  
\quad\text{ as graded algebras}
\, 
$$
and $B$ has homogeneous version isomorphic to $S\ott H$
(as quotients 
%of $T_H(H\ot V \ot H)$ 
via \cref{RewritingTwistedProduct,FilteredAlgAsQuotients})
with respect to some choice of generating relations.
Such a PBW deformation is {\em strong}
when 
the canonical map of \cref {defn:strongPBW}
provides the isomorphism.
}
\end{definition}
%%%%%%%%%%%%%%%%%%

\vspace{2ex}

\begin{remark}{\em 
Following a historic abuse of terminology, if a filtered algebra $B$
is defined originally by a choice of generating relations,
then we say $B$ is a
PBW deformation
to indicate it is a PBW deformation
with respect to that original choice.
}
\end{remark}

\vspace{2ex}

%%%%%%%%%%%%%%%%%%%%%%%%%%%%% 
\begin{remark}\label{DeformationImpliesPBW}
  {\em  
If $S$ is quadratic and $\sA_t$ is a graded deformation of $\sA=\ttp$,
then any fiber  $\sA_t|_{t=c}$  ($c\in k$)
  is isomorphic to a strong PBW deformation 
  of $\sA$
  as a filtered algebra, e.g., see ~\cite[Theorem 4.2]{SW-DefThyHopfActions}.
In fact, this statement is true more generally as we show next with
a shorter direct proof.
}
\end{remark}
%%%%%%%%%%%%%%%%%%%%%%%%%%%%%%%%%%%%%%%%%

\vspace{2ex} 

\begin{prop}
  \label{not-nec-quadratic}
Every fiber of a graded deformation of a twisted
tensor product algebra $S\ott H$ is isomorphic
as a filtered algebra to a strong PBW deformation
of $S\ott H$.
\end{prop}

\begin{proof}
Set $W=H\ot V\ot H$ where $S=T_k(V)/I$ as before.
By \cref{RewritingTwistedProduct}, we may write
$$
A\ =\
S\ott H
\ \cong\
T_H(W)/(I\cup \R')
$$
for $\R'$ the space of twisting relations given by \cref{twisting-relns}.
Let $A_t$ be a graded deformation of $A$ and
let $B=A_t|_{t=c}$ for some $c$ in $k$.
Then $\gr B\cong A$ as graded algebras
via a map that takes a coset representative in $A_i$ of
an element in $(\gr B)_i$ to itself, for each degree $i$.

As in the proof of \cref{FilteredAlgAsQuotients}, lifting the generators
of $\gr B$ to $B$ gives a surjective filtered algebra
homomorphism
$$
\psi:T_H(W)\longrightarrow B
\, .
$$
The induced map on associated graded algebras
is the canonical quotient map
$$
\psi_{\gr}: T_H(W)\longrightarrow A=T_H(W)/(I\cup \R').
$$
As this is surjective, 
an induction on filtered degree shows that $\psi$
maps each filtered component of $T_H(W)$
{\em onto} 
the corresponding filtered component of $B$.

We set $J=\ker\psi$ and
$\LH[J]=\{\LH[f]: 0\neq f \in J\}$.
Notice that 
$(\LH[J])=\ker(\psi_{\gr})$:
one inclusion is clear;
for the reverse inclusion, we take $0\neq a\in T_H(W)_n$ in
$\ker(\psi_{\gr})$ and find
$b\in\mathcal F_{n-1}(T_H(W))$ with $\psi(b)=\psi(a)$,
so $a-b\in J$ with $\LH[a-b]=a$.
Then surjectivity of $\psi_{\gr}$
gives
$$
T_H(W)/(\LH[J])
\ =\
T_H(W)/\ker \psi_{\gr}
\ \cong\
A
\, .
$$
(see~\cite{SW-DefThyHopfActions}).
Thus
$$
(\LH[J])=(I\cup \R')
\, .
$$

Now choose a homogeneous basis of $I$ and a basis
of $\R'$. For each basis element $r$, choose an
element $p_r$ in $J$ with $\LH[p_r]=r$
and let $\P$ be the $k$-span of these elements $p_r$.
Then
$$ 
(\LH[\P])=(I\cup \R')=(\LH[J])
\, .
$$
We claim that $J=(\P)$.
Note first that $(\P)\subseteq J$ since $\P\subseteq J$.
For the reverse inclusion, we use induction on filtered degree,
with the degree~0 case holding since $J\cap H=0$.
Take $f\in J$ of
filtered degree $n\geq 1$. Since
$\LH[f]\in(\LH[\P])$, we may write
$$
\LH[f]=\sum_i a_i\, \LH[p_i]\, b_i
$$
for some $p_i\in\P$ and homogeneous elements
$a_i,b_i$ with
$\deg(a_i)+\deg(p_i)+\deg(b_i)=n$.
Then
$$
f-\sum_i a_i\, p_i\, b_i
$$
lies in $J$ and has strictly smaller filtered degree
(or is zero), so lies in $(\P)$ by induction.
Hence $f\in(\P)$, and it follows that $J=(\P)$.

We have shown that 
$
B\cong T_H(W)/(\P)
$
and that the canonical epimorphism
$$
T_H(W)/(\LH[\P])\longrightarrow\gr B
$$
is an isomorphism.
Thus $B$ is a strong PBW deformation of $A$.
\end{proof}

\vspace{2ex}

%%%%%%%%%%%%%%%%%%%%%%%%%%
\subsection*{Examples}
Various examples arise in combinatorics and representation theory, 
see \cref{Intro}.
We next give some specific details for one class 
of examples, Ore extensions, beginning with
a concrete example.
We consider graded skew Clifford algebras in
\cref{GSCA}
and double Ore extensions in \cref{DOE}.

\vspace{2ex}

   %%%%%%%%%%%%%%%%%%%%%%
          \begin{example}\label{ASDim2}
     {\em  Consider the algebra 
$
      k\langle x_1, x_2 \rangle\, /\,
      (
      \, x_2 x_1 - q\, x_1 x_2 +  x_1^2\, ) 
$
     for $q$ in $k^{\times}$.
      To illustrate notation used throughout, 
we rewrite this algebra as the quotient  
            $$
            B \ =\ T_H(W)\, /\, \big(\,
            1_H\ot x_2\ot x_1  - q\, x_1 \ot x_2 \ot 1_H 
     + x_1^2\, \big)
      \, ,
      $$
      for $H = k[x_1]$, $V=kx_2$, and $W = H\ot V\ot H$.
     Let $S=k[x_2]$.  
      We identify $x_2$ in $V$ with $1_H\ot x_2\ot 1_H$ in $W$
     so that in terms of the $H$-bimodule action on $W$,
$$
B \ =\  T_H(W)\, /\,
\big(\, x_2 x_1 -q\, x_1 x_2 + x_1^2 \, \big)
      \, .
      $$
Then for the filtration with $\deg x_1=0$ and $\deg x_2 =1$,
      \begin{itemize}[leftmargin=3ex, itemsep=2ex]
\item $B$ is a strong PBW deformation
         of the quantum plane, i.e.~of the
         twisted tensor product 
            $$
     A 
   \  =\ k\langle x_1, x_2 \rangle / (\, x_2 x_1 - q\, x_1 x_2\, )
   \ \cong\ 
   T_H(W)/\big( \, x_2x_1 - q\,  x_1 x_2\, \big)
    \ \cong\
    k[x_2]\ott    k[x_1]  
   $$
   for twisting map $\tau:k[x_1]\ot k[x_2]\rightarrow
   k[x_2]\ot k[x_1]$
   given by $x_1\ot x_2 \mapsto q^{-1}\, x_2 \ot x_1$,
  and
   \item
   $B$ is isomorphic as a filtered algebra
    to the fiber $A_t|_{t=1}$
    of the graded
 deformation $A_t=A[t]$ of $A$
 with multiplication~$\star$ determined by
 $$
 x_2 \star x_1 = x_2 x_1 
 \qquad\text{ and }\qquad
 x_1 \star x_2 = x_1 x_2 +  q^{-1}\, x_1^2 \, t
 $$
 (for elements in $A$ denoted by their coset representatives).
 \end{itemize}
}
          \end{example}
 %%%%%%%%%%%%%%%%%%%%%

          \vspace{2ex}
          
 %%%%%%%%%%%%%%%%%%%%%
          \begin{remark}
            \label{ASremark}
            {\em
             A linear change of generators realizes the algebra $B$
             in the last  example as
              either
      the quantum plane
      $
      k\langle x_1, x_2 \rangle/( x_2 x_1 - q\, x_1 x_2) 
      $
            or the Jordan plane  
$
     \mathcal{J}= k\langle x_1, x_2 \rangle/( x_2 x_1 - x_1 x_2 - x_1^2) 
     $
     depending on the value of $q$.
     Thus $B$ is     an Artin--Schelter regular algebra of 
          global dimension $2$,
          see  Zhang~\cite[Theorem~0.1]{Zhang1998},
~\cite[Example 2.1.2 and Theorem 2.2.1]{Rogalski15},
and~\cite[Example 1.9]{Rogalski24}.
For connections to graded skew Clifford algebras,
  see 
\cref{GSCAexample1,GSCAexample1b},  
and~\cite[Corollary~4.3]{CassidyVancliff2010}.
These algebras are examples of Ore extensions,
  which we treat more generally in the next example.
  }
  \end{remark}

  \vspace{2ex}
  
 %%%%%%%%%%%%%%%%%%%%%         
%\subsection*{Ore extensions}
\begin{example}
\label{OreExtensions}
  {\em 
(Ore extensions) Let $\Ho$ be a $k$-algebra.
Let $\sigma$ be an algebra automorphism of $\Ho$ and 
let $\delta$ be a $\sigma$-derivation,
that is,
$$
\delta ( h h') = \delta(h)h'+ \sigma(h)\delta(h')
\qquad\text{ for }\quad h,h'\in \Ho.
$$
The {\em Ore extension} $\Ho[x;\sigma,\delta]$ is the $k$-algebra generated by $x$
and by $\Ho$ as a subalgebra, subject to relations 
$$
    xh = \sigma(h) x + \delta(h)
\qquad\text{ for }
h\in \Ho
\, .
$$
It may be realized as a PBW deformation of a twisted tensor product algebra 
$\ttp$ for $S = k[x]$: 
Define a twisting map $\tau: \Ho\ot S\rightarrow S\ot \Ho$ by
$$\tau(h\ot x) = x\ot \sigma^{-1}(h)
\qquad\text{ for all } h\in \Ho
$$
and extend (uniquely) to $\Ho\ot S$. 
The Ore extension $\Ho[x; \sigma,\delta]$ is a filtered algebra with $\deg x = 1$
and $\deg h = 0$ for all $h$ in $H$, and its 
associated graded algebra and homogeneous version are both 
isomorphic to $\ttp$ under the canonical map of \cref{Epimorphism}.
Thus $\Ho[x;\sigma,\delta]$ is a strong PBW deformation of $\ttp$. 
}
\end{example}

\vspace{2ex}

%%%%%%%%%%%%%%%%%%%%%%%%%%%%%%%%%%
\subsection*{PBW Deformations versus graded deformations}
We will need the notion of doubly Noetherian algebras 
from~\cite{YZ}, noting that all finite dimensional algebras
are doubly Noetherian.

\vspace{2ex}

\begin{definition}
{\em  An algebra $H$ 
is  {\em doubly Noetherian} if its enveloping algebra 
$H^e=H\ot H^{\op}$ is Noetherian.
}
\end{definition}

\vspace{2ex}

We now connect graded deformations to PBW deformations
and generalize a result from~\cite{SW-DefThyHopfActions}. 

%%%%%%%%%%%%%%%%%%%%%%%%%%%%%%%%%%
 \begin{thm}\label{PBW-iff-deformation}
   Let $\ttp$ be a twisted tensor product.
   Then: 
   \begin{itemize}[itemsep=1.5ex]
   \item Every fiber
of a graded deformation of $\ttp$ is isomorphic 
to a strong PBW deformation of $\ttp$ as a filtered algebra.
     \item 
   Every strong PBW deformation of $\ttp$ is isomorphic to a fiber of some 
   graded deformation of $\ttp$ as a filtered algebra.
        \item 
          Every PBW deformation of $\ttp$ is a strong PBW deformation
          provided $H$ is 
   doubly Noetherian.
   \end{itemize}
 \end{thm}
 %%%%%%%%%%%%%%%%%%%%%%%%%%
 \begin{proof}
The first statement is \cref{not-nec-quadratic}, and the
second statement follows from 
\cite[Theorem~3.8]{SW-DefThyHopfActions}. 

For the third statement, we observe 
from the proof of \cref{RewritingTwistedProduct}
that the $n$-th graded component of 
$T_H(W)/(I\cup \R')$
is isomorphic 
to that of $\ttp$ as a vector space, 
and the isomorphism 
given by the proof is a map of right $H$-modules. 
Thus 
 a vector space basis for $V$ gives  
 rise to a finite generating set for each graded component 
 of $T_{\Ho}(W)/(I \cup \R')$ as a right $\Ho$-module. 
Consequently, each graded component is finitely generated 
 as an $\Ho$-bimodule. 
The third statement then follows from 
\cite[Proposition~3.5]{SW-DefThyHopfActions}. 
\end{proof}
   %%%%%%%%%%%%%%%%%%%%%%

%%%%%%%%%%%%%%%%%%%%%%%%%%%%%%%%%%%%%%%%%%%%%%%%%%%%%%%%%%%%%%
%%%%%%%%%%%%%%%%%%%%%%%%%%%%%%%%%%%%%%%%%%%%%%%%%%%%%%%%%%%%%%
%%%%%%%%%%%%%%%%%%%%%%%%%%%%%%%%%%%%%%%%%%%%%%%%%%%%%%%%%%%%

\vspace{3ex}

\section{Twisted product resolutions and chain maps}
\label{sec:spr}

Our main results will involve an algebra $S$ that is quadratic,
and more specifically, Koszul.
To this end, we will set up some notation and recall
some standard homological constructions.
We fix an algebra $H$.

   %%%%%%%%%%%%%%%%%%%%%%%%%%%%%%%%%%%%%%%%%%%%%%%%%%%%%%%%%
 
\vspace{2ex}

   \subsection*{Twisting with quadratic algebras}
   Let $S=T_k(V)/ (\R)$ be a quadratic algebra defined by a subspace
   of relations
$\R\subset V\ot V$.
We consider a
PBW deformation $B$ of $S\ott\Ho$.

By the proof of 
\cref{not-nec-quadratic},
we may choose a presentation
of $B$ so that its homogeneous version
is
$$B_{\hom} =
T_{\Ho}(\Ho\ot V \ot \Ho)/(\R' \cup \R)\cong \ttp
\, ,$$
and thus
\begin{equation}\label{eqn:Hlab}
  B =  \chabl \ =\ T_{\! _H}(\Ho\ot V \ot \Ho)/ (\P\cup \P')
\end{equation}
for vector spaces
$$
\begin{aligned}
  \P & =  \{ r -\alpha(r)-\beta(r) : r\in \R\} & & \text{\em
    (deformed   quadratic relations)}\quad \text{and}  \\
 \P' & =  \{ r - \lambda(r) : r \in \R' \} & & \text{\em (deformed twisting relations)}
\end{aligned}
$$
defined by some $k$-linear parameter functions 
\[
  \alpha: \R\longrightarrow \Ho\ot V\ot \Ho , \ \ \
   \beta: \R \longrightarrow \Ho , \ \ \
   \lambda: \R'\longrightarrow \Ho \, . 
 \]

   \vspace{2ex}
 
\subsection*{Twisting with Koszul algebras}
We now assume further that the quadratic algebra
$S = T_k(V)/(\R)$ is 
Koszul, i.e., that
the following complex is exact
(termed the {\em Koszul resolution}, also denoted $K_S$ to
emphasize the algebra $S$):
\begin{equation}
  \label{koszulres}
  K\sd\ : \ \ \cdots\longrightarrow K_3\stackrel{d_3}{\longrightarrow}
  K_2 \stackrel{d_2}{\longrightarrow} 
  K_1 \stackrel{d_1}{\longrightarrow}
  K_0 \stackrel{m}{\longrightarrow} S\longrightarrow 0
\end{equation}
with $K_0 = S\ot S$, $K_1=S\ot V\ot S$,
$K_2=S\ot \R \ot S$, and 
$K_n=S\ot \tilde K_n\ot S$ where
\begin{equation}\label{Koszulterms}
  \tilde K_n = \bigcap _{j=0}^{n-2} (V^{\ot j}\ot \R 
               \ot V^{\ot (n-2-j)} ) 
               \quad\text{ for } n\geq 2\, . 
             \end{equation}
The map $m=m_S$ is multiplication on $S$, and the 
differentials $d_i$ are induced by those for the (reduced) bar 
resolution under the canonical inclusion of each 
$K_n$ into $(\BB_S)_n$:
\begin{equation}\label{eqn:iotaSn}
  (\iota_{_S})_n: K_n\hooklongrightarrow S\ot V^{\ot n}\ot S
\hooklongrightarrow S\ot S^{\ot n} \ot S
=(\B_S)_n \longtwoheadrightarrow (\BB_S)_n .
\end{equation}
The twisting map $\tau: \Ho\ot S\rightarrow S\ot \Ho$
restricts to a map
$\tau: \Ho\ot V\rightarrow V\ot\Ho$
where we view $V$ as a subspace of $S$
(as $\tau$ is graded).
As noted in \cref{TwistingPreservesRelations},
iterated twisting by $\tau$ preserves the ideal $(\R)$ of $T_k(V)$.
In particular, as $\R$ is the degree $2$ component
of $(\R)$,
the map $(1\ot\tau)(\tau\ot 1)$ on $\Ho\ot V\ot V$
restricts to a map 
$$
(1\ot \tau)
(\tau\ot 1):
\Ho\ot \R \longrightarrow \R\ot \Ho 
. 
$$

\vspace{2ex}

%%%%%%%%%%%%%%%%%%%%%%%%%%%%%%%%%%%%%%
%%%%%%%%%%%%%%%%%%%%%%%%%%%%%%%%%%%%%%
%%%%%%%%%%%%%%%%%%%%%%%%%%%%%%%%%%%%%%
\subsection*{Twisting and Koszul relations}
We fix a twisted tensor product algebra $A =\ttp$.
Recall that we assume throughout that the twisting map 
$\tau$ respects the grading on $S$, for $H$ in degree $0$.

We will need some results from~\cite{SW-twisted,TTP-AWEZ} 
that we summarize here. 
As before, we identify $\bar S=S/k1_S$ with the 
positively graded subspace  $\bar S = \oplus_{i>0} S_i$
where $S_i$ is the $i$-th graded component
$(V^{\ot i}+(\R))/(\R)$ of $S$.
We identify
$$
V\ot \bar H, \ \bar H \ot V, \ V\ot V, \text{ and } \R
$$
with subspaces of $\bar A \ot \bar A \subset A\ot A$
where $\bar H$ and $V$ are identified with 
subspaces of $\bar A\subset A$.
We also identify $A$ with $S\ot H$ as a vector space as needed,
and suppress tensor symbols in $A$
to avoid confusion with tensor symbols in bar resolutions.
The element $1_A$ when appearing in outermost tensor factors will often be
suppressed, and accordingly we also identify 
   $V\ot \bar H$, \ $\bar H \ot V$, \ $V\ot V$, and $\R$
    with 
    $k$-vector subspaces of
    $$(\BB_A)_2 = A\ot \bar A \ot \bar A \ot A
    \subset A\ot A \ot A \ot A = (\B_A)_2
    \, .
    $$
    The space of twisting relations (see
\cref{twisting-relns})
\begin{equation*}
   \R' = \Span_k \{ h\ot v\ot 1_H - 1_H\ot \tau(h\ot v)  : 
   h\in \bar H, v\in V  \} \subset \Ho\ot V\ot \Ho 
 \end{equation*}
will be identified with 
 \begin{equation}\label{liberty3}
   \R' = \Span_k \{ h\ot v - \tau(h\ot v)  : 
   h\in \bar H, v\in V  \} \subset (H\ot V)\oplus (V\ot H) 
  \subset (\B_A)_2 
   \, . 
 \end{equation}
 When working in $\BB_A$, we identify $\R'$ with its image
 under the projection $\B_A\to\BB_A$.
 
 \vspace{2ex}
 
\subsection*{Twisted bar and Koszul resolutions} 
We twist 
the reduced bar or Koszul resolution of $S$
with the reduced bar resolution of the algebra $\Ho$ as 
in~\cite{SW-twisted,TTP-AWEZ}. 
Specifically, consider resolutions 
$$
\begin{aligned}
%\quad
  C\sd:\quad \cdots \longrightarrow & \ \, C_2 \longrightarrow
  C_1 \longrightarrow C_0 \longrightarrow 0
\ \ \text{ of } S \text{ as an $S$-bimodule and}\\
%\quad
D \sd:\quad \cdots \longrightarrow & \ D_2 \longrightarrow D_1 \longrightarrow D_0 \longrightarrow 0
\ \ \text{ of } H \text{ as an $H$-bimodule}\, 
\end{aligned}
$$
with $D\sd=\BB_H$  and either $C\sd=K_S$ or $C\sd=\BB_S$.
The {\em twisted product resolution} 
is the total complex $(C\ott D)_{\sd}$ of the double complex 
$C\sd\ot D\sd$ which in degree $n$ is  
\begin{equation}\label{eqn:res-X}
 (C\sd\ot D\sd)_n = \bigoplus_{i+j=n} C_i \ot D_j\,
  .
\end{equation}

The $A$-bimodule structure on each component $C_i \ott D_j$ 
is defined by iterated twisting.
It can be shown that the complex~(\ref{eqn:res-X})
is a projective resolution of $\ttp$ as an
$(\ttp)$-bimodule; see~\cite[Lemma~3.5]{SW-twisted} and~\cite[Section 9]{TTP-AWEZ}.

We take a closer look at the choice $C\sd = K_S$, 
the Koszul resolution of $S$ (see \cref{koszulres}). 
The twisted product resolution
$X\sd=K_S\ott \BB_{\Ho}$ 
has $n$-th component
\begin{equation}\label{eqn:xij}
  X_n=\bigoplus_{i+j=n}X_{i,j}
  \qquad\text{ for } X_{i,j} = (K_S)_i\ot (\Ho\ot\bar{\Ho}^{\ot j}\ot \Ho) 
  \qquad i,j\geq 0\, . 
\end{equation}
The twisting map provides an isomorphism of
bimodules over $A=\ttp$:
\begin{equation}\label{CompactX}
X_{i,j}  
 \ \cong \  
  A \ot \left( \cap_{\ell=0}^{i -2}  (V^{\ot \ell}\ot \R\ot V^{\ot (i-2 -\ell)})
  \right) \ot \bar{\Ho}^{\ot j}\ot A 
  \quad\text{ for }\ i \geq 2
\end{equation}
with
$$
X_{0,j} \cong A\ot k\ot \bar H^{\ot j}\ot A
\qquad\text{ and }\qquad
X_{1,j} \cong A \ot V\ot \bar H^{\ot  j} \ot A
\, .
$$
Specifically, this isomorphism is given by first moving
the leftmost tensor component $H$ in
$X_{i,j}\subset S^{\ot(i+2)}\ot H^{\ot (j+2)}$ further left across copies of $S$ 
by applying the inverse of the  iterated twisting
map \cref{IteratedTwisting} 
(after tensoring with
identity maps on the right).
(Recall that the space of quadratic relations $\R$ is preserved
by \cref{TwistingPreservesRelations}.)
Then move the rightmost tensor component $S$ further right
across copies of $H$ 
with an analogous iterated twisting map
followed by projection $H\mapsto \bar H$ on each $H$-component
except the very last.

\vspace{2ex}

\subsection*{Chain maps}
In~\cite{TTP-AWEZ}, we used 
twisted Alexander--Whitney and Eilenberg--Zilber maps
to construct chain maps between
resolutions, culminating in the following theorem.  
 Iterated twisting preserves each space $\tilde K_n$
in \cref{Koszulterms}, so the inclusion
$\iota_{_S}:K_S\longrightarrow\BB_S$
is compatible with $\tau$.
Theorem~9.3 of~\cite{TTP-AWEZ}, applied to this inclusion
and the identity on $\BB_H$, gives the following result.

  %%%%%%%%%%%%%%%%%%%%
\begin{thm} \cite[Theorem~9.3]{TTP-AWEZ}
  \label{ChainMaps}
 Let $X\sd$
be the twisted product resolution~\cref{eqn:xij} for $\ttp$.
There are $(\ttp)$-bimodule chain maps preserving internal degree
$$
\pi: \BB_{\ttp}   \longrightarrow X\sd 
\quad\text{and}\quad 
\iota: X\sd \longrightarrow  \BB_{\ttp}
$$
for which 
$
\pi \, \iota %: (C \ot ^\tau D)_n \rightarrow (C \ot ^\tau D)_n 
= 1_{X}\, . 
$

\end{thm}

We see in the next lemma, adapted from~\cite{SW-DefThyHopfActions},
that a chain map $\iota$ can be chosen essentially to preserve the
twisting relations and the Koszul relations in the low degree components
of the Koszul resolution.

    %%%%%%%%%%%%%%%%%%%
\begin{lemma}
  \label{ExplicitValues}
    There is a  chain map $\iota:X\rightarrow \BB_{A}$
    as in~\cref{ChainMaps} for which
     \begin{itemize}
        \setlength{\itemsep}{.5ex} 
    \item
     $\iota(X_{1,1})$ is
       the $A$-bimodule span of
      $\R'$,
\item 
     $\iota(X_{2,0})$ is
     the $A$-bimodule span of
     $\R$,
     \item
  $\iota(X_{3,0})$ is 
   the $A$-bimodule span of
$  ( \R \ot V)
\cap ( V\ot \R )$, and
     \item
  $\iota(X_{2,1})$ is 
  contained in the $A$-bimodule span in $(\BB_A)_3$ of
  $$
 \big( (V\ot \R') 
\oplus 
(\bar H\ot \R)\big)
\ \cap\ 
\big((\R'\ot V) 
\oplus
(\R\ot \bar H)\big)\, .
$$
\end{itemize}
  \end{lemma}
  %%%%%%%%%%%%%%%%%%
  \begin{proof}
   Let $\iota=\EZt(\iota_{_S}\ot 1_{\BB_H})$ where
    $\iota_{_S}: K_S\rightarrow \BB_S$ is the inclusion map 
    of \cref{eqn:iotaSn} and 
  \[
    \EZt=\pr_{\BB_A} \, \varrho^{-1}\, \theta:\
    \BB_S\ot \BB_H \rightarrow \BB_{\ttp}
\]
is the twisted Eilenberg-Zilber map, where $\theta$ is a 
  shuffle map, $\varrho^{-1}$ is a twisted perfect shuffle map,
  and $\pr_{\BB_A}:\B_A\mapsto \BB_A$ is 
  canonical projection, see~\cite[Section 4]{TTP-AWEZ}.
  As in the proof of~\cite[Lemma A.2]{SW-DefThyHopfActions},
  we may verify the claims by chasing through the various shuffle
  constructions using general properties of twisting maps.
\end{proof}

We also may choose the chain map 
$ \pi$ of~\cref{ChainMaps}
to act essentially as the identity on $\bar H\ot \bar H$ and $\R$,
vanish on $V\ot \bar H$
(that is, when inputs are in the chosen order),
and act as the twisting map on $\bar H\ot V$
(when inputs are out of order).
We record this observation with the next lemma,
in which we identify
$X_{i,j}$ with a subspace of 
$$   A \ot V^{\ot i} \ot \bar{\Ho}^{\ot j}\ot A$$
by writing $X_{i,0} \subset  A\ot V^{\ot i}\ot A$ and
$X_{0,j} = A\ot \bar H^{\ot j}\ot A$ and using the isomorphism of 
(\ref{CompactX}) to avoid excessive notation.
Here we identify $H$ and $V$ with subspaces of $A$ in
the outer tensor components and write 
$\pr_{\bar\Ho}:\Ho\rightarrow \bar \Ho$, $h\mapsto \bar h$
for the projection map
and $\bar\tau:H\ot V \rightarrow V\ot \bar H$
for the composition $\bar\tau=(1\ot\pr_{\bar \Ho})\, \tau$.

%%%%%%%%%%%%%%%%%%%%
\begin{lemma}\label{PiInLowDegree}
  There is a chain map $ \pi:\BB_A\longrightarrow X$
  as in~\cref{ChainMaps}
  for which
\begin{equation*}
  \begin{aligned}
       &\pi(\bar h\ot \bar h')
    &&=\ 1_A \ot \bar h \ot \bar h'  \ot 1_A  &&\quad\text{ in }
    X_{0,2},\\
        &\pi\, ( r) 
    &&=\
1_A\ot r \ot 1_A 
&&\quad\text{ in } X_{2,0}\, , \\
         &\pi( v h\ot \bar h')
     &&= \
  \  v\ot \bar h \ot \bar h' \ot 1_A
  &&\quad\text{ in } X_{0,2}\, ,
  \ \ { and } \\
&\pi(\bar h\ot v  h')
&&=\
\bar\tau(\bar h\ot v) \ot  \bar h'\ot 1_A
-  1_A \ot  \bar\tau(\bar h\ot v)  \ot h'
 &&\quad\text{ in } X_{0,2}\oplus X_{1,1}\, 
\end{aligned}
\end{equation*}
  for all $h,h'$ in $H$, 
  $v$ in $V$, and $r$ in $\R$.
\end{lemma}
\begin{proof}
  Use \cite[Lemma 9.1]{TTP-AWEZ}
  to construct an $A$-bimodule homomorphism
  $\pi_{_{S,H}}: \BB_S\ott\BB_H \rightarrow K_S\ott \BB_H$
  as in the proof  of~\cite[Lemma A.6]{SW-DefThyHopfActions}.
  Then define $\pi = \pi_{_{S,H}}\, \AWt$
  for the twisted Alexander--Whitney map $\AWt: \BB_A\rightarrow
  \BB_S\ott \BB_H$ of \cite[Section 4]{TTP-AWEZ}
  given by $\AWt = \phi\circ \varrho$ for $\varrho$ a twisted perfect
  unshuffle map and $\phi$  a front/back face map.
  Using the identity 
  $\tau(h\ot 1) = 1\ot h$ for all $h\in H$, one verifies the 
   claimed identities by calculations similar to those in the proof of 
~\cite[Lemma A.6]{SW-DefThyHopfActions}.
One may replace expressions 
$\tau(h\ot v) =\sum {}^{h_1}v\ot h_2$ there
(written with Sweedler's notation) for $h$ in a Hopf algebra by 
more general expressions 
$\tau(h\ot v) = \sum_i v_i\ot h_i$ for $h$ in $H$.
  \end{proof}
  %%%%%%%%%%%%%%%%%%

\vspace{2ex}

%%%%%%%%%%%%%%%%%%%%%%%%%%%%%%%%%%%%%%%%%%%%%%%%%%%%%
%%%%%%%%%%%%%%%%%%%%%%%%%%%%%%%%%%%%%%%%%%%%%%%%%%%%%
%%%%%%%%%%%%%%%%%%%%%%%%%%%%%%%%%%%%%%%%%%%%%%%%%%%%%
\section{Explicit PBW deformation conditions}
\label{sec:ParametersToCochains}
As before, we take an algebra $\Ho$,
a graded Koszul algebra $S = T_k(V)/(\R)$,
and a twisting map $\tau: H\ot S \rightarrow S\ot H$ that
respects the grading on $S$.
We will extend results of 
\cite{Khare}, \cite{SW-Koszul},
\cite{SW-DefThyHopfActions}, and \cite{WW} to describe 
PBW deformations of twisted tensor products $\ttp$.

Recall (as in \cref{eqn:Hlab})
that a PBW deformation of $A=\ttp$ arises as a quotient algebra
\begin{equation}\label{eqn:Hlab2}
   \chabl = T_{\Ho}(\Ho\ot V \ot \Ho)/ (\P\cup \P')
\end{equation}
for vector spaces
$$
\begin{aligned}
  \P & =  \{ r -\alpha(r)-\beta(r) : r\in \R\} & & \text{(deformed
    Koszul relations) \ and}\\
 \P' & =  \{ r - \lambda(r) : r\in \R' \} & & \text{(deformed twisting
   relations)}
\end{aligned}
$$
given by some $k$-linear parameter functions 
\[
  \alpha: \R\longrightarrow H\ot V\ot H , \ \ \
   \beta: \R \longrightarrow H , \ \ \
   \lambda: \R'\longrightarrow H . 
 \]

 \vspace{2ex}
 
 \begin{remark}
   \label{ReplaceAlpha}
{\em  We may replace $\alpha$
 by a parameter function 
 $\R\rightarrow V\ot \Ho$
without changing the algebra $\chabl$, 
for $V\ot \Ho$ identified with the subspace $k1_{\Ho}\ot V\ot \Ho\subset 
\Ho\ot V\ot \Ho$. Indeed,
the proof of~\cite[Proposition B.1]{SW-DefThyHopfActions} is
valid in this more general setting, since it only depends on
properties of the twisting map $\tau$. 
Thus if $\cH_{\lambda,\tilde\alpha, \tilde \beta}$
      is defined by parameter functions
        $$\tilde\alpha: \R\rightarrow H\ot V\ot H, \qquad 
        \tilde\beta: \R\rightarrow H, \qquad\text{ and }\quad
        \lambda:\R'\rightarrow H ,
     $$
then there are parameter functions 
     $\alpha: \R\rightarrow k1_H\ot V\ot H$ and 
     $\beta: \R\rightarrow H$
for which
$ \cH_{\lambda, \tilde\alpha, \tilde \beta} = \chabl$.
}
\end{remark}

\vspace{3ex}

\subsection*{Parameter functions as cochains}
We now explain how the $k$-linear functions 
\[
   \alpha: \R \longrightarrow V\ot \Ho, \ \ \
    \beta: \R\longrightarrow \Ho, \ \ \
    \lambda: \R'\longrightarrow \Ho
  \]
define $2$-cochains on the resolution
  $X\sd=K_S\ott\BB_\Ho$
   (see \cref{eqn:xij})
  of
  $\A=\ttp$,
\begin{equation}\label{CochainParameters}
   \alphax: X_2 \longrightarrow \A, \ \ \
    \betax: X_2\longrightarrow \A, \ \ \
    \lambdax: X_2\longrightarrow \A ,
\end{equation}
that is,
$\A$-bimodule homomorphisms from
  $X_2=X_{0,2}\oplus X_{1,1}\oplus X_{2,0}$ to $\A$.

We extend $\alpha,\beta$ to $2$-cochains
 $
 \alphax:  X_2\rightarrow \A$ and 
% \quad\text{ and }\quad 
 $\betax:  X_2\rightarrow \A$
 by projecting onto the direct summand $X_{2,0}=(S\ot \R \ot S) 
\ot (\Ho\ot\Ho)$ of $X_2$
and then applying the
$\A$-bimodule homomorphisms
defined by
\begin{equation}\label{CochainAlpha}
 \begin{aligned}
   &\alphax:  X_{2,0}\longrightarrow \A,
   \qquad
 &1_S\ot r\ot 1_S
 \ot
 1_H\ot 1_H
 \longmapsto \alpha(r) \in \A, \\
 &\betax:  X_{2,0}\longrightarrow \A,
 \qquad
 &1_S\ot r\ot 1_S
 \ot
 1_H\ot 1_H \longmapsto \beta(r)\in \A
 \,  
 \end{aligned}
\end{equation}
for $r$ in $\R$.
Similarly, $\lambda$ extends to a $2$-cochain $X_2\rightarrow A$
by projecting onto
$X_{1,1}
=(S \ot V\ot S) \ot (\Ho\ot \bar H\ot \Ho)$
and then applying the $A$-bimodule homomorphism
defined by
\begin{equation}\label{CochainLambda}
 \begin{aligned}
\lambdax: X_{1,1} &\longrightarrow A,
\\ \ \ 
(1_S\ot v\ot 1_S)
\ot
(1_H\ot h\ot 1_H)
&\longmapsto
\lambda\big(1_H\ot v\ot h -\tau^{-1}(v\ot h)\ot 1_H\big)
\in H
\, ,
\end{aligned}
\end{equation}
for $h$ in $\bar H$ and $v$ in $V$.

\vspace{2ex}

\subsection*{Three cohomology conditions}
We now give three cohomological conditions on the cochains
$\lambdax$, $\alphax$, $\betax$ necessary and sufficient
for a PBW deformation.
For this, we need the Gerstenhaber bracket
$$
[\mu,\mu']_{_{\BB_{\! A } }}\  :=\  \mu\circ \mu' + \mu'\circ \mu 
\qquad\text{ of $2$-cochains } \mu, \mu' \text{ on } \BB_A 
$$
where 
\begin{equation}\label{circle-prod-defn}
  (\mu\circ\mu' )( 1\ot x\ot y\ot z \ot 1) 
  = \mu(1\ot\mu'(x\ot y) \ot z\ot 1) -
  \mu (1\ot x\ot \mu'(y\ot z)\ot 1) 
\end{equation}
for $x,y,z$ in $A$~\cite{GerstenhaberSchack}. 
We sometimes view $\mu$, $\mu'$ as functions on 
$\B_A$ by precomposing with the projection
$\pr_{\BB_A}:\B_A\rightarrow \BB_A$. 
This bracket operation can be transported to $X$
via the chain maps $\iota :X\rightarrow \BB_A$
and $\pi : \BB_A\rightarrow X$ introduced in  
\cref{ChainMaps}:

\vspace{1ex}

\begin{equation}\label{eqn:Xbracket}
[\eta, \eta']_{\X} = \iota^*[\, \pi^*\eta,\ \pi^*\eta'\ ]_{_{\BB_{\! A}}}
\qquad\text{ for $2$-cochains } \eta, \eta' \text{ on } X 
\, . 
\end{equation}

\vspace{2ex}
 
  %%%%%%%%%%%%%%%%%%%%%%%%%%%% 
\begin{thm}\label{hom-condns} 
Let $S$ be a graded Koszul algebra and $\Ho$ an algebra.
A filtered algebra $B$  is a strong PBW deformation of 
a twisted tensor product algebra $\ttp$ if and only if 
$B=\chabl$
for some  $\alpha,\beta,\lambda$ for which  
\begin{itemize}
  \setlength{\itemsep}{.75ex} 
    \item[(a)]\ \ $d^*(\alphax+\lambdax) = 0$, 
    \item[(b)]\ \ $[\alphax+\lambdax,\ \alphax + \lambdax]=2\, d^*\betax$, 
    \item[(c)]\ \ $[\lambdax + \alphax,\ \betax]= 0$ 
  \end{itemize}
  as cochains on 
$X=K_S\ott \BB_\Ho$.
  \end{thm}
  %%%%%%%%%%%%%
  \begin{proof}
    We use \cref{PBW-iff-deformation}
    and the chain maps $\iota$ and $\pi$ of 
 \cref{ChainMaps}. 

    Given a strong PBW deformation of $A=\ttp$, 
 we form the homogenized version $A_t$ as in 
 \cref{HomogenizedVersion} which is a graded deformation of $A$
 and hence defined in terms of multiplication maps 
 $\mu_i:A\ot A\rightarrow A$ as in \cref{DeformationMultiplication}. 
 We use the induced multiplication on $A[t]$ to relate the maps 
 $\mu_1$ and $\mu_2$ to $\lambda$, $\alpha$, $\beta$
 and show that 
 $$\alphax +\lambdax = \iota^*(\mu_1) 
 \quad\text{ and }\quad 
 \betax= \iota^*(\mu_2) 
 $$
 on $X_2$.
 We may check the three conditions by taking advantage of the fact that 
 $$
 \pi^* \iota^* \mu = \mu \quad\text{ on } \text{Im}\, \iota
 \quad\text{for all cochains }\mu
 $$
 since 
 $\pi\, \iota = 1$ on $X$ implies
 $\iota^* \pi^* \iota^* = \iota^*$.
 Specifically, we
 adapt the proof of ~\cite[Theorem~9.1]{SW-DefThyHopfActions}
for the special case when $H$ is a Hopf algebra 
to this more general setting,
as arguments there ultimately relied only on 
properties of the twisting map $\tau$.
A lengthy analysis verifies Condition (b) for the square 
bracket 
with arguments for Conditions (a) and (c) more straightforward.
For certain key calculations, we 
replace expressions
$\tau(h\ot v) =\sum {}^{h_1}v\ot h_2$ in the proof of~\cite[Theorem 9.1]{SW-DefThyHopfActions}
given using Sweedler's notation for $h$ in a Hopf algebra  by 
more general expressions 
$\tau(h\ot v) = \sum_i v_i\ot h_i$ for $h$ in $H$
wherever they appear. 
Arguments there also relied on ~\cite[Lemmas A.2 and A.6]{SW-DefThyHopfActions}
which
we replace by
 Lemmas~\ref{ExplicitValues} and~\ref{PiInLowDegree}
 here.
 We leave details to the reader.

Conversely, given the three homological conditions,
we define
$$
 \mu_1=\pi^*(\alphax +\lambdax)
 \quad\text{ and }\quad 
 \mu_2= \pi^*(\betax)
 \, 
 $$
 and adapt and expand the proof of~\cite[Theorem~10.1]{SW-DefThyHopfActions}
 to the setting when $H$ is not necessarily a Hopf algebra.
Condition (a) implies that $\mu_1$ is a cocycle so defines a
first-level deformation of $A$.
We may use Condition (b) to
show this extends to a second-level deformation and Condition (c)
to show this extends to a third-level deformation
as in the proof of~\cite[Theorem~10.1]{SW-DefThyHopfActions}
using
the twisted Alexander--Whitney map $\pi$
and Eilenberg--Zilber map $\iota$.

We specifically supply some details missing
in that proof and give arguments that hold in our more general setting.
Condition~(b) implies that 
$$
\omega := \delta_3^*(\mu_2)-\tfrac12\, [\mu_1, \mu_1]
$$
is a coboundary and one may check that
$\iota^*(\omega)=0$, see the
proof of~\cite[Theorem~10.1]{SW-DefThyHopfActions}.

Choose a homogeneous $2$-cochain $\mu$ on $\BB_A$ of internal degree $-2$
with $\delta^*\mu=\omega$.
Set $\mu'=\pi^*\iota^*\mu$ and $\eta=\mu'-\mu$.
Then $$
\delta^*\mu'=0,
\qquad \iota^*\eta=0,
\qquad\text{ and }
\delta^*\eta=-\omega
\, .
$$
Since $\delta^*(\mu_2+\eta)=\tfrac12[\mu_1,\mu_1]$,
the maps $\mu_1$ and $\mu_2+\eta$ define a second-level deformation.
To extend this deformation to the third level, we next show that
$\iota^*[\mu_1,\eta]=0$.

For $s\in S_2$ and $h\in \bar H$, consider
$x=s\ot h$ in the unreduced bar resolution
for $A$,
i.e., 
$$
x=1_A\otimes s\, 1_H\otimes1_S\, h\otimes1_A
\qquad\text{ in }\ 
(\BB_A)_2
\, .
$$
The twisted Alexander--Whitney map $\AWt: \BB_A\rightarrow
  \BB_S\ott \BB_H$,
  see~\cite[Section 4]{TTP-AWEZ} and \cite[(A.8)]{SW-DefThyHopfActions},
gives
$$
\begin{aligned}
  \AWt(x)
  \ 
={}&\ \ \ \, (1_S\otimes s\otimes1_S\otimes1_S)
       \otimes(1_H\otimes h)\\
&-(s\otimes1_S\otimes1_S)
       \otimes(1_H\otimes1_H\otimes h)\\
&+(s\otimes1_S)
\otimes(1_H\otimes1_H\otimes h\otimes1_H)
\, .
\end{aligned}
$$
Each summand has an internal unit, so this is zero
as we are working with
reduced resolutions.
Thus $\pi(S_2\otimes \bar H)=0$.
Here we extend $\pi$ and all cochains on $\BB_A$
to the unreduced bar resolution $\B_A$ by precomposing with projection.
Calculation gives the remaining degree-two
Alexander--Whitney formulas, 
see~\cref{PiInLowDegree}, \cite[Section~4]{TTP-AWEZ}, and \cite[(A.8)]{SW-DefThyHopfActions},
which can be used with the last observation to verify that
$$
\pi \delta_3
\qquad\text{ and }\qquad
[\pi^*(\alphax +\lambdax), \pi^*(\alphax +\lambdax)]
$$
both vanish on $V\ot V \ot H$ and $V\ot H\ot V$.
Hence
$$
\omega(V\otimes V\otimes H)
=\omega(V\otimes  H\otimes V)=0.
$$
Then as $\delta^*\eta=-\omega$ and $\deg\eta=-2$,
for any $v,w\in V$ and $h\in H$,
\begin{equation}
  \label{EtaFormulas}
\eta(v\ot wh)=\eta(vw \ot h)+\eta(v \ot w)h
\qquad\text{ and }\qquad
\eta(vh \ot w)=\eta(v \ot hw).
\end{equation}

Since $\eta(\mathcal R)=0$, these identities imply that
$\eta$ factors through multiplication
on
$$
(V\otimes VH)+(VH\otimes V)
\subset (\BB_A)_2
\, .
$$
Specifically, the map
$$
m: V\otimes V\otimes H \cong V\otimes VH
\longrightarrow S_2H
$$
has kernel $\mathcal R\otimes H$.
For $r=\sum_i v_i\otimes w_i\in\mathcal R$ and $h\in H$,
the first identity of  \cref{EtaFormulas}
gives
$$
\sum_i\eta(v_i \ot w_i h)
=
\eta\Big(\sum_i v_iw_i \ot h\Big)
+\eta\Big(\sum_i(v_i \ot w_i)\Big)h
=0 + 0 = 0
$$
since $\sum_i v_iw_i=0$ and $\eta(r)=0$.
Thus there is a well-defined linear map
$$
f:S_2H\longrightarrow H
$$
satisfying
$\eta(v\ot wh)=f(vwh)$
for $v,w$ in $V$ and $h$ in $H$.
Since $hw\in VH$, the second identity
of  \cref{EtaFormulas} then gives
$$
\eta(vh\ot w)=\eta(v\ot hw)=f(v(hw))=f((vh)w)
\, .
$$
Hence, for $m$ again denoting the multiplication map,
$$\eta=f\, m
\qquad\text{ on }\qquad
(V\otimes VH)+(VH\otimes V)
\, .
$$

Now we turn to $[\mu_1, \eta]$.
On $(\mathcal R\otimes V)\cap(V\otimes\mathcal R)$,
the circle product  $\mu_1\circ\eta$ vanishes because
$\eta(\mathcal R)=0$, while $\eta\circ\mu_1$ vanishes
as $\eta=f\, m$ and $\mu_1$ is a cocycle.
Hence  the cochain $\iota^*[\mu_1,\eta]$ is zero on $X_{3,0}$.
It
vanishes on the other components of $X_3$ 
as it has degree $-3$.
Hence $\iota^*[\mu_1,\eta]
=0$ as desired.

We replace $\mu_2$ by the cochain $\mu_2+\eta$
noting that $\iota^*(\mu_2+\eta)=\betax$.
Condition~(c) then implies
$$\iota^*[\mu_1, \mu_2 + \eta]=0
\, .
$$
Since $\iota^*$ induces an isomorphism on cohomology,
the third obstruction to lifting the second level deformation defined
by $\mu_1$ and $\mu_2+\eta$ to a third level deformation
is a coboundary, and the deformation
extends to the third level.

We use arguments of Braverman and Gaitsgory~\cite{Braverman-Gaitsgory}
to show this partial deformation extends to arbitrary level: obstructions for lifting
an $i$-th level to $(i+1)$-th level deformation vanish
as the relevant Hochschild cohomology vanishes, i.e.,
$\HH^{3, -(i+1)}(A) \equiv 0$ for $i\geq 3$.
Indeed, we constructed
the resolution $X$ for $A$ using the Koszul resolution
with
$X_3=X_{0,3} \oplus  X_{1,2} \oplus X_{2,1} \oplus X_{3,0}$
generated by elements of internal degrees $0$,$1$,$2$,
and $3$, so there are no $3$-cochains
of internal degree $-j$ for $j\geq 4$.
We obtain a graded deformation $A_t$ of $A$ 
whose fiber at $t=1$ is a PBW deformation of $A$ by
\cref{PBW-iff-deformation}.
A lengthy check confirms that the PBW deformation thus defined
is given by the original given parameter functions $\lambda$, $\alpha$, $\beta$.
\end{proof}

  \vspace{2ex}
  %%%%%%%%%%%%%%%%%%%%%%%%%%%%%%%%%%%%%%%%%%%%%%%%%%%%%
%%%%%%%%%%%%%%%%%%%%%%%%%%%%%%%%%%%%%%%%%%%%%%%%%%%%%
%%%%%%%%%%%%%%%%%%%%%%%%%%%%%%%%%%%%%%%%%%%%%%%%%%%%%

\subsection*{Six PBW conditions}
We now interpret~\cref{hom-condns} in terms of six
conditions on the parameter functions $\alpha$, $\beta$, $\lambda$.

\vspace{2ex}

\begin{remark}
  \emph{
  The next theorem corrects two sign errors in
  Theorem~11.2 of~\cite{SW-DefThyHopfActions}
    that were repeated in
    Corollaries~11.19 and~11.22 there.
    In Theorem~11.2, there should be
a negative sign before
$(\lambda\ot 1)(1\ot \alpha)$
in Condition~(2) and
a positive sign before
$(1\ot \lambda)(\alpha\ot 1)$ in Condition~(4).
Corollary~11.22 similarly should have a negative
sign before the last term in Condition~(2) and
a positive sign before the double sum just preceding the equal sign
in Condition~(4).
See \cref{RightHandVersion} for a similar correction
to Corollary~11.19.
Note that the signs are correct in our earlier
work~\cite[Theorem~2.5]{SW-Koszul}.
}
\end{remark}

\vspace{2ex}

In the following statement, 
$\lambda:\R'\rightarrow H$ is 
identified with the map from $H\ot V$ to $H$ given by
precomposing with  
$$h\ot v \mapsto h\ot v \ot 1_H-1_H\ot \tau(h\ot v)
\, .
$$
We compose each of the maps in the statement with the multiplication map 
$T_k(A)\rightarrow A$ for $A=\ttp$ to obtain equality of maps.

\vspace{0ex}

%%%%%%%%%%%%%%%%%%%%%%%%%%
\begin{thm}    %[{\bf 2024 LEFT VERSION}]
\label{SixConditions}
% Assume $H$ is doubly Noetherian.
Let $S$ be a graded Koszul algebra and  $\Ho$ an algebra.
A filtered algebra $B$ is a strong PBW deformation of 
a twisted tensor product algebra $A=\ttp$ if
and only if $B= \chabl$ for some parameter functions 
$\alpha,\beta,\lambda$ such that
\vspace{.5ex}
\begin{itemize}
  \setlength{\itemsep}{.5ex} 
\item[$(1)$] $1\ot\lambda - \lambda (m\ot 1) + (\lambda\ot 1)(1\ot\tau) = 0$,
  \item[$(2)$] 
  $\lambda (\lambda\ot 1) - (\lambda\ot 1)(1\ot\alpha) 
    =     (1\ot\beta) - (\beta\ot 1)(1\ot \tau)(\tau\ot 1)$,
  \item[$(3)$] $(1\ot \alpha) - (\alpha\ot 1)(1\ot\tau)(\tau\ot 1)
  = (\lambda\ot 1)   + (1\ot\lambda)(\tau\ot 1)$,
       \item[$(4)$]
       $(\alpha\ot 1)\big((1\ot\tau)(\alpha\ot 1) - (1\ot \alpha)\big) 
       + (1\ot \lambda)(\alpha\ot 1) 
       = 1\ot\beta - \beta\ot 1$,
  \item[$(5)$] $(\beta\ot 1)\big((1\ot\tau)(\alpha\ot 1) - (1\ot\alpha)\big)
    = -\lambda (\beta\ot 1)$,
    \item[$(6)$] $\alpha\ot 1 - 1\ot\alpha =0$
    \end{itemize}
    \vspace{.5ex}
after applying the multiplication map 
    $T_k(A)\rightarrow A$.
The maps in (1) are defined on $H\ot H\ot V$,
the maps in (2) and (3) on $H\ot \R$,
the map in condition (6) on $(V\ot \R)\cap (\R\ot V)
\subset V\ot V\ot V$, and (6) implies that the maps in (4) and (5) are
defined
on $(V\ot \R)\cap (\R\ot V)$.
  \end{thm}

  \begin{proof}
    The ideas in the proof of~\cite[Theorem~11.2]{SW-DefThyHopfActions}
extend to our more general setting here, since they rely on
properties of the twisting map $\tau$, and not on $H$
being a Hopf algebra.
We replace Lemmas~A.2 and A.6 in~\cite{SW-DefThyHopfActions}
with Lemmas~\ref{ExplicitValues} 
and~\ref{PiInLowDegree} here in order to use a similar argument.
Specifically,
 the three homological conditions of
    \cref{hom-condns}
    on cochains give rise to
    six conditions on the parameter functions.
    Condition (a) on $X_{1,2}$, $X_{2,1}$, and $X_{3,0}$
    gives rise to parameter conditions 
    $(1)$, $(3)$ and $(6)$, respectively.
    Condition (b) on $X_{2,1}$ and $X_{3,0}$ gives parameter 
    conditions $(2)$ and $(4)$, respectively.
    Condition (c) on $X_{3,0}$ gives parameter 
    condition $(5)$.
    Evaluating conditions on other components of $X$ yields
    no additional information.
    For conditions (b) and (c), we express the brackets on $X$
    given by \cref{eqn:Xbracket}
    instead as brackets on the reduced bar resolution $\BB_A$ using
    the chain maps $\iota$ and $\pi$ of \cref{ChainMaps}
    through some intricate analysis.
    We decompose the map $\pi$ in particular using
    the twisted Alexander--Whitney map (see
    the proof of \cref{PiInLowDegree}).

    Note that for Conditions~(2) and~(4), the proof of
    Theorem~11.2 in~\cite{SW-DefThyHopfActions}
    inadvertently dropped a sign in the calculation of
    $[\alphax, \lambdax]$ on $X_{2,1}$  (in the display before
    Eq.~(11.17))
    and on $X_{3,0}$ (from the calculation of $[\alphax, \kappa]$).
    The sign drop was repeated 
    in the summary of brackets on $X_{2,1}$ and $X_{3,0}$
    earlier
    and in the subsection on
    Condition~(b) in the proof,
    with a factor of $2$ temporarily missing from a term
    of $[\alphax+\lambdax, \alphax+\lambdax]$
    as well.
  \end{proof}

\vspace{2ex}

%%%%%%%%%%%%%%%%%%%%%%%%%%%%%%%%%

\begin{remark}
    \label{RightHandVersion}
 {\em 
The six conditions of \cref{SixConditions} may be 
re-expressed after identifying
 $\lambda$ 
 with a function on $V\ot H$ instead of on $H\ot V$.
 Indeed, one just 
 precomposes $\lambda$ with the function
 $V\ot H\rightarrow H\ot V \ot H$ given by
 $$
 v\ot h\mapsto
 1_{\Ho}\ot v\ot h-\tau^{-1}(v\ot h)\ot 1_{\Ho}
 $$
  to obtain analogs of the $6$ PBW conditions
  as in ~\cite[Corollary 11.19]{SW-DefThyHopfActions}.
  Thus
  Corollary~11.19 there holds under the more general hypothesis
  that $H$ be an arbitrary algebra, not necessarily a Hopf algebra,
  after correcting two sign errors:
  there should be a positive sign before
$(\lambda_{_{R} }\tau
\ot 1)(1\ot \alpha)$
in Condition~(2) and
a negative sign before
$(1\ot \lambda_{_R}\tau)(\alpha\ot 1)$ in Condition~(4).
 }
\end{remark}

\vspace{2ex}

\begin{remark}{\em 
    Since every strong PBW deformation is a PBW deformation,
   a filtered algebra $\chabl$
is a PBW deformation of $\ttp$
 for a graded Koszul algebra $S$, an algebra $H$, 
  and a 
  graded twisting map $\tau$
whenever 
parameter functions 
$\alpha,\beta,\lambda$ satisfy 
  the six conditions of \cref{SixConditions}, 
or, equivalently, 
the three conditions of \cref{hom-condns}.
  }
 \end{remark}

 \vspace{2ex}
 
 \cref{PBW-iff-deformation} allows us to drop the adjective ``strong''
 from our previous results for filtered algebras defined
 over doubly Noetherian algebras
 (e.g., when $H$ is finite-dimensional):

 %%%%%%%%%%%%%%%%%
 \begin{cor}
 Suppose $S$ is a graded Koszul algebra and $\Ho$ a doubly Noetherian algebra.
A filtered algebra $B$  is a PBW deformation of 
a twisted tensor product algebra $\ttp$ if and only if 
$$B\ \cong\ \chabl$$
for some  $\alpha,\beta,\lambda$
satisfying the
six conditions of \cref{SixConditions}, 
or, equivalently, 
the three conditions of \cref{hom-condns}.
\end{cor}

\vspace{2ex}

\subsection*{Lifting cocycles}
\cref{SixConditions}
and \cref{hom-condns}  and its proof characterize the Hochschild cocycles that lift
to a graded deformation as we explain next.
In the following corollary, we again identify $\R\subset V\ot V$
with a subset of $A\ot A$ for $A=\ttp$
and use the reduced bar resolution
for expressing Hochschild cohomology
to generalize~\cite[Corollary~11.3]{SW-DefThyHopfActions},
in which it was assumed that $\deg \mu_1=-1$.

  %%%%%%%%%%%%%%%%%%%%%%%%%%%%
\begin{cor}\label{WhichCocyclesLift}
  Let $S$ be a graded Koszul algebra and  $\Ho$ an algebra.
  Let $\mu_1$ be a Hochschild $2$-cocycle of internal degree $-1$ 
  on a twisted tensor product $A=\ttp$. 
    Then $\mu_1$ 
      lifts to a graded deformation of $A$ if and only if there are
      functions $\alpha$, $\beta$, $\lambda$ satisfying
      the six conditions of \cref{SixConditions} for which 
      $$
      \begin{aligned}
      \mu_1(r) = \alpha(r)
      \quad\text{ and }\quad
      \mu_1\big(h\ot v - \tau(h\ot v)\big)
      = \lambda\big(h\ot v\ot 1_H -1_H\ot \tau(h\ot v)\big)
\end{aligned}
$$
for all $r$ in $\R$, $h$ in $H$, and $v$ in $V$.
In this case, replacing $\mu_1$ if necessary by a 
cohomologous cocycle, 
a corresponding second multiplication map $\mu_2$
can be chosen
so that
$$
\mu_2(r)= \beta(r)
\quad \text{ for all }
r \text{ in } \R \, .
$$
 \end{cor}
    %%%%%%%%%%%%%%%%%%%%%

 \vspace{2ex}

 Indeed,
 given $\mu_1$ as indicated
 in the above corollary, we set
$
\widehat\mu_1=\pi^*(\alphax+\lambdax)
$
to obtain a cocycle cohomologous to $\mu_1$
which vanishes on $V\ot H$
and gives that second multiplication map $\mu_2$ as claimed.

 \vspace{2ex}

The methods of Braverman and Gaitsgory~\cite{Braverman-Gaitsgory}
as adapted to our setting 
show that 
all higher obstructions 
to lifting to a graded deformation vanish, as
seen in \cref{PBW-iff-deformation} and \cref{hom-condns}
and their proofs.
The appropriate lifting conclusion is given in the next statement
with
the differential $d^*$ from the reduced bar resolution.
Note that the phrase ``in cohomology'' for Condition~(c) was
inadvertently omitted in
Proposition~10.5 of~\cite{SW-DefThyHopfActions}
as well as the assumption that $\deg \mu_i=-i$.

  %%%%%%%%%%%%%%%%%%%%%%%%%%%%
\begin{prop}
  Let $S$ be a graded Koszul algebra and $\Ho$ an algebra.
A $k$-linear map $$\mu_1: (\ttp)\otimes (\ttp) \rightarrow   \ttp $$
of degree~$-1$ lifts to 
a graded deformation of a twisted tensor product algebra $\ttp$ if and only if there is a
$k$-linear map $\mu_2: (\ttp)\otimes (\ttp) \rightarrow \ttp$ of degree~$-2$ for
which
  \begin{itemize}  \setlength{\itemsep}{.75ex} 
    \item[(a)] \ \ $d^*(\mu_1) = 0$, 
    \item[(b)] \ \ $[\mu_1, \mu_1]=2\, d^*\mu_2$, 
    \item[(c)]\ \ $[\mu_1, \mu_2] = 0$ in cohomology.
    \end{itemize}
  \end{prop}
  %%%%%%%%%%%%%

  \vspace{2ex}
  
%%%%%%%%%%%%%%%%%%%%%%%%%%%%%%%%%%%%%%%%%%
%%%%%%%%%%%%%%%%%%%%%%%%%%%%%%%%%%%%%%%%%%
%%%%%%%%%%%%%%%%%%%%%%%%%%%%%%%%%%%%%%%%%%
\section{Graded Skew Clifford Algebras}
\label{GSCA}

In this section, we show that many graded skew Clifford algebras as 
introduced by Cassidy and Vancliff~\cite{CassidyVancliff2010} are PBW deformations
of twisted tensor products.
Recall that Clifford algebras are precisely the PBW deformations of exterior 
algebras.
Cassidy and Vancliff~\cite[Proposition~4.1]{CassidyVancliff2019} showed that
every nontrivial skew Clifford algebra is a $\ZZ/2 \ZZ$-graded PBW deformation
of a skew exterior algebra, and vice versa.
Here, we consider the graded skew Clifford algebras.
Fix  $n\geq 1$ throughout this section.

We take a {\em system of quantum parameters}
$\mu=\{ \mu_{ij}: 1\leq i, j\leq n\} $, i.e.,
$\mu_{ij}$ in $k^\times$
with $$\mu_{ii}=\mu_{ji}\, \mu_{ij}=1
\qquad\text{ for } 1\leq i,j\leq n
\, ,
$$
so that $\mu$ defines a multiplicatively antisymmetric matrix in $M_n(k)$.
For any sequence of fixed elements $a_1, \ldots, a_n$ in an algebra $A$,
we denote their {\em quantum anticommutator} by
$$
\{a_i, a_j\}_{\mu}\  :=\ a_i a_j + \mu_{ij} \, a_j a_i
\, \quad\text{ in } A
\, .
$$
We consider the {\em quantum/skew exterior algebra}
on $X=k^n$ with $k$-basis $x_1, \ldots, x_n$ 
defined as the quotient of the free algebra
$k\langle x_1, \ldots, x_n \rangle$ by the ideal
of exterior skew relations:
\begin{equation}\label{eqn:skew-ext}
\Wedge_{\mu}\hspace{-.25ex} X
:= k\langle x_1, \ldots, x_n \rangle
/ ( \{x_i, x_j\}_{\mu}: 
1\leq i,j\leq n)
\, .
\end{equation}
A matrix $M$ in $M_n(k)$ is {\em $\mu$-symmetric}
when $M^{ij} = \mu_{ij} \, M^{ji}$ for $M^{ij}$ the $ij$-th entry of $M$.
We fix $\mu$-symmetric matrices $M_1, \ldots, M_n$
throughout.

Recall that elements $a_1, \ldots, a_n$ in an algebra $A$ form a 
{\em normalizing sequence}
if the image $\overline{a}_i$ of $a_i$ is {\em normal} in 
$A(i):=A/(a_1, \ldots, a_{i-1})$ for each $i$,
that is, $\overline{a}_i \, A(i) = A(i)\, \overline{a}_i$.

We recall a construction of  Cassidy and Vancliff
\cite{CassidyVancliff2010,
  CassidyVancliff2019}, see also \cite[Section~5.4]{Rogalski24}. 

\vspace{2ex}

%%%%%%%%%%%%%%%%%%%%%%%%%%%%%
\begin{definition}
  \label{GSCAdef}
{\em   An algebra $\C$ is a 
  {\em graded skew Clifford algebra}
  if $\C$ may be
 generated by $x_1, \ldots, x_n$ in degree $1$
 and $y_1,\ldots, y_n$ in degree $2$
with relations
    $$\{ x_i, x_j \}_{\mu}= \sum_{1\leq m\leq n} M^{ij}_m \, y_m
    \quad\text{ for } 1\leq i,j\leq n $$
    and an additional minimal
    set of homogeneous relations
guaranteeing a 
normalizing sequence $\hat y_1, \ldots, \hat y_n$ in $\C$
spanning  $ky_1+\ldots + ky_n$.
In this case, we set $H=H(\C)=
\langle y_1, \ldots, y_n \rangle$, a subalgebra of $\C$.
}
\end{definition}

\vspace{2ex}

Note that the additional relations giving a normalizing
sequence are  relations of degree~$3$ and of degree~$4$.
    If the $\mu_{ij}$ are all $1$ and the
  $y_1,\ldots,  y_n$ are central in $\C$,
  then $\C$ is  a {\em graded Clifford algebra}.
In that case, the subalgebra $H$ of $\C$
is a commutative
polynomial ring, see \cite{NafariVancliff2015}.

\vspace{2ex}

\begin{remark}{\em 
In the literature, it is sometimes assumed that $M_1,\ldots,M_n$
are linearly independent.
In that case, 
the $y_1, \ldots, y_n$ are linearly independent 
by~\cite[ Lemma 1.13]{CassidyVancliff2010}.
We will not make this assumption on $M_1,\ldots,M_n$ here. 
Instead, for our main results, we make a Hilbert series assumption that will imply
$y_1,\ldots,y_n$ are linearly independent.
}
\end{remark}

\vspace{2ex}
%

%%%%%%%%%%%%%%%%%%%%%%%%%%%%%%%%%%%%%%
%%%%%%%%%%%%%%%%%%%%%%%%%%%%%%%%%%%%%%
\subsection*{PBW basis}
We exhibit a PBW basis explicitly in cases when the graded skew
Clifford algebra has a specific Hilbert series.
Recall that the Hilbert series of a graded algebra $\C$ is 
$$\text{Hilb}(\C,t)=\sum_{i\geq 0} (\dim_k\C_i) \,  t^i
\, ,
$$
   for $\C_i$ the graded component of degree $i$
    in the original grading 
    of \cref{GSCAdef}.
%%%%%%%%%
%%%%%%%%%%%%%%%%%%%%%%%%%%%%%%%%%%%%%%
\begin{lemma}
  \label{PBWbasis}
  Suppose $\C$ is a graded skew Clifford algebra
  as in \cref{GSCAdef}
  with Hilbert series $\frac{1}{(1-t)^n}$.
  Then
  $$
    \{x_1^{a_1}\cdots x_n^{a_n}\
    \hat y_n^{b_n}\cdots \hat y_1^{b_1}:
    0\leq a_i\leq 1,\ 0\leq b_i\}
  $$
  is a $k$-vector space basis of $\C$.
\end{lemma}
%%%%%%%%%%%%%%%%%%%%%%%%%%%%%%%%%%%%%%%%%%%
\begin{proof}
  We first argue that the $k$-span $Z$ of the set
of elements in the statement is all of $\C$.
Set
$$
  \C^{(i)}=\C/(\hat y_1,\ldots,\hat y_i)
  \qquad\text{for }0\leq i\leq n.
$$
We show by descending induction on $i$ that
$\C^{(i)}$ is spanned over $k$ by (the images of)
the monomials
$$
  x_1^{a_1}\cdots x_n^{a_n}\
  \hat y_n^{b_n}\cdots \hat y_{i+1}^{b_{i+1}}
  \qquad\text{for }0\leq a_j\leq 1,\ 0\leq b_j.
$$
For $i=n$, the algebra $\C^{(n)}$ is a quotient
of the skew exterior algebra, since the images of
$y_1,\ldots,y_n$ are zero.
Thus $\C^{(n)}$ is spanned by the ordered
square-free monomials in the $x_j$'s.

Now suppose the claim holds for $\C^{(i)}$.
By the normalizing condition,
$
  \C^{(i-1)}\, \hat y_i
  =\hat y_i\, \C^{(i-1)}
  $,
  which is the ideal
$(\hat y_i)$ in $\C^{(i-1)}$,
    and so
$$
  \C^{(i)}\cong\C^{(i-1)}/(\hat y_i)
  =\C^{(i-1)}/\C^{(i-1)}\hat y_i
$$
(denoting elements by their coset representatives).
Thus any homogeneous element of $\C^{(i-1)}$
of degree $d$ lies in the span of the proposed
monomials modulo $\C^{(i-1)}_{d-2}\hat y_i$.
By induction on graded degree, this last space
also lies in their span.
Taking $i=0$, we conclude that $Z=\C$.

  To see that the elements in the proposed basis
  of $\C$ are independent over $k$, let $Z'$ be
  the graded vector space with formal basis indexed
  by these monomials. Then
  $$
    \Hilb(Z',t)
    =
    \frac{(1+t)^n}{(1-t^2)^n}
    =
    \frac{1}{(1-t)^n}
    =\Hilb(\C,t)
    =\Hilb(Z,t)
    \, .
  $$
  Thus the canonical surjection $Z'\rightarrow Z$
  is an isomorphism, and the proposed basis of $\C$
  is indeed linearly independent.
\end{proof}

    \vspace{2ex}
    
    %%%%%%%%%%%%%%%%%%%%%%%%%
\subsection*{Upper triangular twisting maps}
We rephrase the notion of a normalizing sequence in an algebra
in terms of twisting maps:
For two graded algebras $S$ and $H$ with $H$ generated
by $k$-linearly independent elements $y_1, \ldots, y_n$,
we say that a graded twisting map
$$\tau:
H\ot S
\longrightarrow
%S \hspace{-.25ex}
S \ot H
$$
is
{\em upper triangular} with respect to $y_1, \ldots, y_n$ 
 if
 \begin{equation}\label{UpperTriangular}
    \tau(y_i \ot s) \quad\text{ lies in }\quad S\ot Y_i 
    \qquad\text{ for  }1\leq i \leq n
    \text{ and } s \in S
    \, , 
\end{equation}
    where 
    $Y_i=k \, y_1\oplus\dots\oplus k \, y_i \subset H$.
  
\vspace{2ex}

%%%%%%%%%%%%%%%%%%%%%%%%% 
\subsection*{Graded skew Clifford algebras 
  as deformations}

We now realize any graded skew Clifford algebra $\C$
with a specific Hilbert series
as a deformation of a twisted tensor product
of a skew exterior algebra $\Wedge_\mu \hspace{-.25ex} X$
(as in \cref{eqn:skew-ext})
and the algebra $H=H(\C)=\langle y_1, \ldots, y_n \rangle$
generated by the normalizing sequence
of \cref{GSCAdef}.
Here $X\cong k^n$ is the $k$-vector space generated by 
$x_1, \ldots, x_n$.
We view $\C$ both as a graded algebra with
$\deg x_i=1$ and $\deg y_i=2$
and
as a filtered algebra
with $\deg x_i=1$ and $\deg y_i=0$.
    We write $H_2$ for the homogeneous component of $H$ of $\deg 2$, 
    i.e., $H_2=k \text{-span}\{y_1, \ldots, y_n\}$.
    
   %%%%%%%%%%%%%%%%%%%%%%%%%%%%%%%%%%%%%%%%%%%% 
\begin{thm}
  \label{RightHilbertSeries}
  Suppose $\mathcal{C}$ is a 
   graded skew Clifford algebra as in \cref{GSCAdef}
 with Hilbert series $\frac{1}{(1-t)^n}$.
     If
     $$\textup{Hilb}(H,t)=\frac{1}{(1-t^2)^{n}}\, ,$$
then $\C$  
is isomorphic as a filtered algebra
to the fiber $A_t|_{t=1}$ of a graded deformation $A_t$ of 
  a twisted tensor product algebra
  $$A=\Wedge_\mu \hspace{-.25ex} X
  \ott H
  \, .
  $$
  In this case, the twisting map $\tau$ is 
  upper triangular with respect to the normalizing sequence of $\C$,
  and $\C$ is isomorphic to an algebra 
  $\chabl$ as in \cref{eqn:Hlab}
  with $\alpha\equiv 0$, $\lambda \equiv 0$, and
  $\text{im } \beta \subset H_2$.
  \end{thm}
%%%%%%%%%%%%%%%%%%%%%%%%%%%%%%%%%%%%%%%%%%%
  \begin{proof}
    We again write $\hat y_1, \ldots, \hat y_n$ for the normalizing sequence
    of \cref{GSCAdef}, so
$
H = \langle y_1, \ldots, y_n \rangle
=
\langle \hat y_1, \ldots, \hat y_n \rangle
\, .
$
Set
$Y= k^n$ with $k$-basis $y_1, \ldots, y_n$.

To write the relations defining the normalizing property
more naturally in terms of a twisting map,
we express $\C$ as a quotient of the free $k$-algebra
$T_k(X\oplus Y)$ identified with
$k\langle x_1, \ldots, x_n, y_1, \ldots, y_n\rangle$.
We again use two gradings on $T_k(X\oplus Y)$:
       $$
       \begin{aligned}
&\text{ {\em the original grading}} && \text{ with $\deg x_i=1$ and $\deg     y_i=2$, 
  and }
\\
&\text{ {\em a new grading} } && \text{ with $\deg x_i=1$ and $\deg     y_i=0$.}
\end{aligned}
$$
Since the relations defining $\C$ 
are homogeneous 
in the original grading, we may write $\C$ as
    $$
    \begin{aligned}
      \C = T_k(X\oplus Y)
  \ {\big / } \,
  \big(\, 
  & \{x_i, x_j \}_{\mu}  - \sum_{1\leq m\leq n} M^{ij}_m \, y_m\, ,
  & 
  \\
  &\hat y_i\ot x_j         - \tau(\hat y_i\ot x_j)\, ,
 \quad
 x_i \ot \hat y_j  -  \tau'( x_i \ot \hat y_j)\, ,
 \\
 &
 \hat y_i\otimes \hat y_j 
 - f(\hat y_i\ot \hat y_j)
 - g(\hat y_i\ot \hat y_j) 
   \ :\
 1\leq i, j\leq n
 \,
\big)
\end{aligned}
$$
for some $k$-linear functions
\begin{itemize}
\item
  $\tau: Y\ot X \rightarrow X \ot Y$
  (moves the $y_i$ right)
  \item
  $\tau':   X\ot Y \rightarrow Y \ot X$
  (moves the $y_i$ left),
\item
$f: Y\ot Y \rightarrow Y \ot Y$,
and 
\item
  $g: Y\ot Y \rightarrow
  (T_k(X)_2 \ot Y) 
  \oplus
  (Y\ot T_k(X)_2)
  $
 \end{itemize}
for $T_k(X)_2$ the graded component of $T_k(X)$ of degree $2$
for $X$ in degree $1$.
Without loss of generality, we may assume $g$ outputs terms with
$x_1, \ldots, x_n$ in the preferred order,
i.e.,
$$g: Y\ot Y \longrightarrow W \ot Y$$
for $W=k\text{-span}\{ x_i \ot x_j:
1\leq i < j \leq n\}$.
Indeed, we may 
use the relations involving $\tau$
to rechoose $g$ so that its codomain
is simply 
$T_k(X)_2 \ot Y$.
Then we may 
use the first relations to
rewrite any summands
$x_j\ot x_i \ot y_m$ 
for $i< j$ in the output of $g$
instead as $-\mu_{ji} \, x_i \ot x_j\ot y_m$ 
plus additional terms in $Y\ot Y$ (modulo the ideal of relations).
We may also use the first relations to rewrite any summands
$x_i\ot x_i\ot y_m$ as an element of $Y\ot Y$.
We redefine $f$ to absorb these additional terms
and redefine $g$ so that it only maps into
$W \ot Y$.

We first argue that the PBW basis of $\C$ in \cref{PBWbasis}
renders the relations with $\tau'$ redundant.
Indeed, as elements of $\C$
        (i.e.~modulo the ideal of relations),
$$
x_i\ot \hat y_j = \tau'(x_i\ot \hat y_j) =\tau\, \tau' (x_i\ot \hat y_j) 
\quad\text{ for } 1\leq i,j\leq n\, ,
$$
and we expand in terms of the PBW basis of $\C$
to conclude that
$\tau\, \tau'$ is the identity map.
Hence $\tau$ is bijective with inverse $\tau'$,
and we may remove the relations involving $\tau'$
since
$x_j \ot \hat y_i  -  \tau'( x_j \ot \hat y_i)
=\tau\tau'(x_j \ot \hat y_i)  -  \tau'( x_j \ot \hat y_i)$
for all $i,j$.

We next argue that existence of the PBW basis of $\C$ in \cref{PBWbasis}
implies that $g$ vanishes.
The set
    $$\{\hat y_n^{b_n}\cdots \hat y_1^{b_1}: 
    0\leq b_i\} \ \ \subseteq H
    $$ 
    is $k$-linearly independent
    by \cref{PBWbasis} and
     thus spans a  $k$-subspace of $\C$
     with Hilbert series $(1-t^2)^{-n}$ under the original
     grading.
     As this is also the 
     Hilbert series of $H$ by hypothesis,
     this set is a $k$-basis (PBW basis) for $H$ in $\C$.
     By the defining relations of $\C$, the image of $g(\hat y_i\otimes\hat y_j)$
in $\C$ lies in $H$ and thus in the $k$-span of the
ordered monomials in $\hat y_1,\ldots,\hat y_n$.
On the other hand, by our choice of $g$, this image
lies in the $k$-span of the PBW basis elements
$x_ix_j\, \hat y_m$ with $i<j$.
The linear independence of the PBW basis of
\cref{PBWbasis} thus forces $g\equiv 0$.

     Thus
      $$
    \begin{aligned}
      \C = T_k(X\oplus Y)
  \ {\big / } \,
  \big(\, 
  & \{ x_i, x_j \}_{\mu}  - \sum_{1\leq m\leq n} M^{ij}_m \, y_m\, ,
  & 
  \\
  &\hat y_i\ot x_j         - \tau(\hat y_i\ot x_j)\, ,
  \\
 &
 \hat y_i\otimes \hat y_j 
 - f(\hat y_i\ot \hat y_j)
   \ :\
 1\leq i, j\leq n
 \,
\big)
\end{aligned}
$$
for some $k$-linear functions
\begin{itemize}
\item
  $\tau: Y\ot X \rightarrow X \ot Y$ (defining a twisting on vector spaces), and
 \item
   $f: Y\ot Y \rightarrow Y \ot Y$ (defining the subalgebra $H$ of $\C$).
 \end{itemize}
 
We next observe that
 $\C$ may be written as a quotient 
 of a tensor algebra over $H$.
Let $V= k^n$ with basis elements $v_1, \ldots, v_n$
and $W=H\ot V \ot H$.
Set $x_i=1\ot v_i \ot 1$ in $W$ for $1\leq i\leq n$.
Consider the quotient algebra
 $$
    \begin{aligned}
      B = T_H(W)
  \ {\big / } \,
  \big(\, 
  & \{ x_i, x_j \}_{\mu}  - \sum_{1\leq m\leq n} M^{ij}_m \, y_m\, ,
  & 
  \\
  &\hat y_i\otimes x_j         - \tau(\hat y_i \ot x_j)\, 
   \ :\
 1\leq i, j\leq n
 \,
 \big)
 \, .
\end{aligned}
$$
Note that
as we are tensoring over $H$ in the above quotient,
we do not require analogs of the relations in $\C$ defined
by the function $f$,
   as $f$ just records the algebraic structure of $H$.
   
We observe that $\C  \cong B$ as filtered algebras
under the new grading.
Indeed,
the filtered algebra homorphism 
$$
T_k(X\oplus Y)
\ \longrightarrow\
T_H(W) 
\ \longrightarrow\
B 
$$
that sends $x_i$ and $y_i$ to their namesakes in $T_H(W)$
and then projects to $B$
contains the ideal of relations
defining $\C$ in its kernel.
Thus it induces an algebra map
$\C \rightarrow B$.
An inverse map arises from
the algebra homorphism 
$
T_H(W) 
 \rightarrow
\C
$
that sends $x_i$ and $y_i$ to their namesakes in $\C$,
since the kernel of
this map contains the ideal of relations defining $B$.

Note that 
$\Wedge_{\mu}  \hspace{-.25ex} X $, defined in \cref{eqn:skew-ext},
has $k$-basis 
$\{x_1^{a_1} \cdots x_n^{a_n}: 0\leq a_i\leq 1\}$.
Using the mixed relations given by $\tau$, the skew
anticommutator relations, and the PBW basis of $H$,
we may express every monomial in $\C$ in terms of the
PBW basis of \cref{PBWbasis} without increasing its degree
in the new filtration.
Thus the PBW basis is compatible with this filtration.
As $\gr \C \cong \gr B$, 
the PBW basis of $\gr \C$
gives a PBW basis of $\gr B$,
and we may identify
$\Wedge_{\mu}\hspace{-.25ex} X$
with the subalgebra of $\gr B$
generated by (the images of) $x_1, \ldots, x_n$
in $\gr B$, which skew commute.

We next argue that $\gr B$
is isomorphic to a twisted tensor product
$\Wedge_{\mu}  \hspace{-.25ex} X 
       \ott H$.
Consider the isomorphism
of $k$-vector spaces 
 \begin{equation*}
       \label{MapToUntwistedTensorProduct}
       \gr B \ \overset{\sim}{\longrightarrow}\
       \Wedge_{\mu}  \hspace{-.25ex} X 
       \ot H
     \, 
   \end{equation*}
given by
$$x_1^{a_1} \cdots x_n^{a_n} \ \hat y_n^{b_n} \cdots
\hat y_1^{b_1}
   \ \mapsto\
   x_1^{a_1} \cdots x_n^{a_n} \ot  \hat y_n^{b_n} \cdots 
   \hat y_1^{b_1}\, 
   $$
   for $0\leq a_i\leq 1$, $0\leq b_i$,
   where we   regard the input as elements of the PBW basis of $\gr B$
   and suppress tensor symbols.
   This map thus takes the subalgebras 
   $\Wedge_{\mu} \hspace{-.25ex} X$
   and $H$ 
     of $\gr B$
    isomorphically to the separate tensor factors
    of the codomain.
It also sends
   $
  \hat y_i\,  x_j $ to $
        \tau(  \hat y_i\otimes x_j ) $
        for  $1\leq i,j\leq n$,
and so   $\gr B$ is a twisted tensor product:
 $$\gr B \ \cong\  \Wedge_{\mu} \hspace{-.25ex} X \ott H$$
  for $\tau: Y\ot X \rightarrow X \ot Y$ extended 
  via \cref{eqn:taumm} 
  (see~\cite{CSV})
to an invertible
  twisting map
  $$
    \tau:    H \ot 
        \Wedge_{\mu}\hspace{-.25ex} X
        \longrightarrow \Wedge_{\mu}\hspace{-.25ex} X \ot H
        \, 
        $$
        using PBW bases.
Since $\hat y_1, \ldots, \hat y_n$ is a normalizing sequence in $\C$,
the twisting map $\tau$ is upper triangular.

To see that $B$ is a strong PBW deformation of its homogeneous
version 
$B_{\text{hom}}$
(still under the new grading),
we use \cref{RewritingTwistedProduct}
and \cref{eqn:taumm}:
$$
\begin{aligned}
   B_{\text{hom}}
  \ &=\  T_H(W)
      \, {\big / } \,
        \big(
        \  \{ x_i, x_j \}_{\mu}  \, ,
        \ \ 
        \hat y_i\otimes  x_j
        -
        \tau(  \hat y_i\otimes x_j )
        : 
        1\leq i,j\leq n
        \,
        \big)
\\ \rule{0ex}{2ex}
\ & \cong\ \Wedge_{\mu}\hspace{-.25ex} X \ott H
\\ \rule{0ex}{2ex}
\ &\cong\ 
\gr B \ 
\, 
\end{aligned}
$$
as graded algebras under the new grading.
Specifically, the surjective graded algebra map of
   \cref{Epimorphism},
  $
B_{\text{hom}} \rightarrow \gr B
$,
is an isomorphism
and $B$ is a strong PBW deformation.

By \cref{PBW-iff-deformation},
$\C \cong B$ is isomorphic to a fiber $A_t|_{t=1}$
of a graded deformation $A_t$ of
$B_{\text{hom}} \cong \Wedge_{\mu}\hspace{-.25ex} X\ott H$
as a filtered algebra in the new grading.
By~\cref{SixConditions},
$$\C\cong B = \chabl$$
       for some $k$-linear parameter functions 
$  \alpha, 
   \beta, 
   \lambda$ as in \cref{eqn:Hlab},
   and we observe that
    $\alpha\equiv 0$ and $\lambda \equiv 0$.
\end{proof}

\vspace{2ex}

 %%%%%%%%%%%%%%%%%%%%%%%%%%%%%%%%%%%%%%%%%%%%
 \begin{cor}
   \label{NormalizingInH}
  Suppose $\mathcal{C}$ is a 
  graded skew Clifford algebra as in \cref{GSCAdef}
    with Hilbert series $\frac{1}{(1-t)^n}$
    and 
    normalizing sequence $\hat y_1, \ldots, \hat y_n$.
    Suppose that $\hat y_1, \ldots, \hat y_n$ is also  a normalizing
    sequence in
    $H=H(\C)$.
   Then $\C$  
is isomorphic as a filtered algebra
to the fiber $A_t|_{t=1}$ of a graded deformation $A_t$ of 
  a twisted tensor product algebra
  $$A=\Wedge_\mu \hspace{-.25ex} X
  \ott H
  \, .
  $$
      \end{cor}
      \begin{proof}
Since $\hat y_1,\ldots,\hat y_n$ is a normalizing
sequence in $H$, the ordered monomials
$
\hat y_n^{b_n}\cdots\hat y_1^{b_1}$
for $b_i\geq 0$
span $H$ over $k$.
By \cref{PBWbasis},
these monomials are linearly
independent.  Thus
$
\Hilb(H,t)= (1-t^2)^{-n}
$
and
\cref{RightHilbertSeries} applies.
\end{proof}

  \vspace{2ex}
 
 %%%%%%%%%%%%%%%%%%%%%%%%%%%%%%%%%%%%5
 \begin{remark}\label{cor:skew-gr-Cl}
   \emph{
    If the elements in a normalizing sequence $\hat y_1,
    \ldots, \hat y_n$
    of the graded skew Clifford algebra $\mathcal{C}$
        with Hilbert series $\frac{1}{(1-t)^{n}}$
    as in 
  \cref{GSCAdef}
  commute or skew commute,
  i.e., there are $q_{ij}\in k^{\times}$ for which
$$\hat y_i \hat y_j = q_{ij} \, \hat y_j \hat y_i 
    \text{ for all } 1\leq i,j\leq n,
    $$
    then    \cref{NormalizingInH} implies that
    $\C$ is the fiber of a graded deformation of a twisted 
    tensor product $$\Wedge_{\mu}\hspace{-.25ex} X \ott H
    \, .
    $$
}
\end{remark}

\vspace{2ex}

An Artin--Schelter regular graded $k$-algebra 
with Hilbert series $(1-t)^{-n}$ and global dimension $n>0$ 
is called
a {\em quantum projective space ${\mathbb{P}}^{n-1}$},
see~\cite[Definition 4.1]{CassidyVancliff2010}. 
We consider some examples
with \cref{cor:skew-gr-Cl} in mind.

\vspace{2ex}

          \begin{example}\label{GSCAexample1b}
            \emph{
              Quantum affine $n$-spaces provide simple examples.
          Specifically, let $B$ be the $k$-algebra with generators
$x_1,\ldots,x_n$ and relations
$$
x_jx_i=q_{ij} \, x_ix_j \qquad 1\leq i,j \leq n,
$$
where $q_{ij}\in k^\times$
with $q_{ji}\, q_{ij} = 1$ and $q_{ii}=1$.
Then $B$ is an AS-regular
graded skew Clifford algebra with Hilbert series
$(1-t)^{-n}$. The elements $y_i=x_i^2$ skew commute,
so \cref{NormalizingInH}
implies $B$ is a fiber of a
graded deformation of $\bigwedge_\mu X\otimes_\tau H$,
where $H=k\langle y_1,\ldots,y_n\rangle$ and
$$
\tau(y_i\otimes x_j)=q_{ij}^{-2}\ x_j\otimes y_i
\, .
$$
Here $\mu_{ij}=-q_{ij}^{-1}$ for $i\neq j$
and $\mu_{ii}=1$.
}
\end{example}
%%%%%%%%%%%%%%%%

\vspace{2ex}

%%%%%%%%%%%%%%%%%%%%%%%%%%%%%%%%%%%
\begin{example}
\label{GSCAexample1}
  {\em
Let $\C$ be the algebra generated by $x_1,x_2$ in degree $1$
                with defining relation
        $$
        \begin{aligned}
        x_1 x_2+  x_2 x_1 = \lambda\, x_1^2 
      \end{aligned}
      $$
      for some $\lambda$ in $k^{\times}$, see~\cite{VeerapenSurvey}.
      Then $\C$ is a graded skew Clifford algebra with
      redundant additional generators
      $y_1=x_1^2$ and $y_2=x_2^2$ which are central.
It is a quantum projective space ${\mathbb{P}}^1$.
\cref{NormalizingInH}
implies that $\C$
    is the fiber of a graded
      deformation
      of a twisted tensor product $A$
      of an exterior algebra $S$ (with generators in degree $1$)
      and a commutative polynomial ring $H$
      (with generators in degree $0$ for the deformation grading):
      $$
      A\ =\
      \big(k\langle x_1, x_2 \rangle/
      (x_1^2, x_2^2, x_1 x_2 +  x_2 x_1) \big)
      \ott k[y_1, y_2]
                \, ,
                $$
                with $\tau(y_j\ot x_i)= x_i\ot y_j$.
      Alternatively, a change of basis
(say $x_1' = x_1$, $x_2'=x_2 - \frac{\lambda}{2}x_1$)
      realizes $\C$ as a quantum plane
(due to the $+$ sign in the relation $x_1x_2+x_2x_1$), which already is a twisted
      tensor product (see~\cref{ASDim2} and  \cref{ASremark}).
    }
          \end{example}
          %%%%%%%%%%%%%%%%%%%%%%

          \vspace{2ex}
          %%%%%%%%%%%%%%%%%%%%%%

          %%%%% %%%%%%%%%%%%%%%%%%%%%%
           %%%%% %%%%%%%%%%%%%%%%%%%%%%
 \subsection*{Homogenizations and twists}
        
 We next consider twists of graded Clifford algebras
 and homogenizations of (ungraded) skew Clifford algebras.

A {\em twist} $\C'$ of
a graded algebra $\C$
arises from twisting 
the multiplication of $\C$ by a graded automorphism $\phi$
of $\C$.
Specifically, $\C' = \C$ as a $k$-vector space but with multiplication
$$
a * b = a\, \phi^i(b)
\qquad\text{ for } a\in \C_i, \ b\in\C
  \, ,
  $$
where subscript denotes the graded component,
see Nafari and Vancliff~\cite[Definition~1.4]{NafariVancliff2015}
and also Zhang~\cite{Zhang1996}.

  Cassidy and Vancliff~\cite[Section~5]{CassidyVancliff2019}
          describe the graded skew Clifford algebras
          that arise as
          {\em homogenizations} of (ungraded) skew Clifford algebras:
          any {skew Clifford algebra}
$$
k\langle x_1, \ldots, x_n\rangle  
\, / \,  
\big(\, 
\{x_i, x_j\}_{\mu}= \sum_{1\leq m\leq n} M^{ij}_m  
\quad\text{ for } 1\leq i,j\leq n  
\, \big)  
$$ 
defines a graded skew Clifford algebra
$$
\C=k\langle x_1, \ldots, x_n\rangle[ y_1, \ldots, y_n]
\, / \, 
\big(\, 
\{x_i, x_j\}_{\mu}= \sum_{1\leq m\leq n} M^{ij}_m \, y_m 
\quad\text{ for } 1\leq i,j\leq n 
\, \big) 
$$
with $y_1, \ldots, y_n$ central,
called the (nonstandard)
{\em homogenization of the skew Clifford algebra}.

In the next corollary, following Nafari and Vancliff~\cite[Theorem 1.3b]{NafariVancliff2015}, we call a
graded skew Clifford algebra {\em regular} if it is
quadratic, Auslander-regular of global dimension $n$,
and Cohen--Macaulay with Hilbert series $(1-t)^{-n}$.
Recall that for any graded skew Clifford algebra,
$H(\C)$ is the algebra generated by $y_1, \ldots, y_n$
as in \cref{GSCAdef}.

%%%%%%%%%%%%%%%%%%%%%%%%%%%%%%%%%%%%5
\begin{cor}
  \label{SpecialCases}
  Suppose $\mathcal{C}$ is a graded skew Clifford algebra which is
  \begin{itemize}[leftmargin=4ex,itemsep=.75ex]
    \item a graded Clifford algebra, or 
    \item  regular and a twist of a regular graded Clifford algebra
      with $k$ algebraically closed,
   or
  \item
      the homogenization of a skew Clifford algebra.
    \end{itemize}
    If $\C$ has Hilbert series $\frac{1}{(1-t)^n}$,
    \rule[-2ex]{0ex}{5ex}
    then $\C$ is the fiber of a graded deformation of a twisted 
    tensor product $\Wedge_{\mu} \hspace{-.25ex} X \ott H(\C)$ for
    $X=k^n$.
      \end{cor}
  \begin{proof}
    Say $\mathcal{C}$ is regular and  a twist of
    a graded Clifford algebra
   $\mathcal{C'}$. 
By Nafari and Vancliff~\cite[Theorem~2.4]{NafariVancliff2015},
     the subalgebra $H=H(\C)$ 
 of $\mathcal{C}$ is a twist of the subalgebra $H'=H(\C')$ of
 $\mathcal{C'}$,
 see~\cite[Definition~1.4]{NafariVancliff2015}.
    Thus $\mathcal{C}$ and $\mathcal{C'}$
    have the same Hilbert series
and $H$ and $H'$ have the same Hilbert series.
As $y_1, \ldots, y_n$ in $\mathcal{C'}$ commute 
by definition, 
the ordered monomials 
 $y_1^{b_1} \cdots y_n^{b_n}$
   for $0\leq b_i$
   span $H'$.
   By \cref{PBWbasis},
   these monomials
   are $k$-linearly independent,
   and thus
   $$
   \Hilb(H,t)=\Hilb(H',t) = (1-t^2)^{-n}
   \, .
   $$
   We may therefore apply
   \cref{RightHilbertSeries}
   for the first two bullets.
   For the third bullet,
  we apply
\cref{cor:skew-gr-Cl}.
\end{proof}

\vspace{2ex}

\begin{example}
  \label{GSCAexample2}
  \emph{
  Let $\C$ be the algebra generated by $x_1,x_2,x_3$ with relations
  $$
  \begin{aligned}
    x_1 x_2 + x_2x_1 = 0,
    \quad
    x_1 x_3 + x_3 x_1 = c \, x_2^2,
    \quad
    x_2 x_3 + x_3 x_2 = c\, x_1^2
  \end{aligned}
  $$
  for $0\neq c$ in $k$.
  Then $\C$ is an Artin--Schelter regular
  algebra of global dimension $3$ 
  with Hilbert series
  $(1-t)^{-3}$
  for $x_1, x_2, x_3$ in degree $1$,
  see Rogalski~\cite[Example 2.1.5]{Rogalski15}
  and Nafari, Vancliff, and Zhang~\cite[Example~1.9, Case~(v)]{NafariVancliffZhang2011}.
It is also a quantum projective space ${\mathbb{P}}^2$. 
  Here $$y_1=x_1^2,\quad y_2 = x_2^2,\quad y_3=x_3^2$$
  are central in $\C$ and
\cref{SpecialCases}
  applies to $\C$ as a graded Clifford
  algebra with redundant generators $y_1, y_2, y_3$:
  $\C$ is the fiber of a graded deformation of
  $\Wedge \hspace{-.25ex} X \ot k[y_1, y_2, y_3]$
  for $X=k^3$.
  Note the twisting map $\tau$ is trivial here.
}
 \end{example}

 \vspace{2ex}

\begin{example}
\emph{
Let $q\in k^\times$ with $q^2\ne 1$, and let $B$ be the $k$-algebra
generated
by $x_1$, $x_2$, and $x_3$ with defining relations
$$
x_2x_1=q^{-1}\, x_1x_2,
\quad
x_3x_2=q^{-1}\, x_2x_3,
\quad
x_3x_1=-q^{-2}\, x_1x_3+q^{-1}\, x_2^2
\, .
$$
Here 
$B$ is a twist of the graded Clifford algebra
$$
k\langle u_1,u_2,u_3\rangle/
\big(
u_2u_1+u_1u_2,\;
u_3u_2+u_2u_3,\;
u_3u_1+u_1u_3+u_2^2
\big)
$$
via the graded automorphism $\phi$ given by
$\phi(u_j)=(-q)^{j-1}u_j$ for $1\leq j\leq 3$
and is an AS-regular graded skew Clifford algebra of
global dimension $3$ with Hilbert series $(1-t)^{-3}$
(as it is an iterated
graded Ore extension of $k[x_1]$).
The elements $y_i=x_i^2$ satisfy
$$
y_i\, x_j=q^{2(j-i)}\, x_j\, y_i
\qquad\text{ for } 1\le i,j\le 3
\, .
$$
In particular, the $y_i$ skew commute
and form
a normalizing 
sequence in $B$ and also in $H=\langle y_1, y_2, y_3\rangle$.
\cref{SpecialCases}
implies that $B$ is the fiber of a graded deformation
of 
$$
      A\ =\
      S
      \ott  H
                \, ,
                $$     
the twisted tensor product of the quantum exterior algebra
$$
S=
 k\langle x_1, x_2 , x_3\rangle/
 (x_1^2, \ x_2^2, \ x_3^2, \ x_2 x_1 -q^{-1}  x_1 x_2, 
 \ x_3    x_2-q^{-1}x_2 x_3, \ x_3 x_1+q^{-2} x_1 x_3) 
       $$
       and the quantum affine space
       $$
       \hspace{-11ex}
       H=
        k\langle y_1, y_2 , y_3\rangle/
 (y_2 y_1 -q^{-4} y_1 y_2, 
 \ y_3    y_2- q^{-4}y_2 y_3,
 \ y_3 y_1-q^{-8} y_1 y_3) 
 \, ,
 $$
with twisting map $\tau: H\ot S \rightarrow S \ot H$ defined by
$$
\tau(y_i\otimes x_j)=q^{2(j-i)}\ x_j\otimes y_i
\qquad
\text{ for }  1\leq i, j\leq 3
\, .
$$
Alternatively, we may appeal to \cref{NormalizingInH} directly.
}
\end{example}

%%%%%%%%%%%%%%%%%%%%%%%%%%%%%%%%%%%%%%%%%%
\vspace{2ex}

\subsection*{PBW deformations as graded skew Clifford algebras}
Here we present an effective converse of
\cref{RightHilbertSeries}
and exhibit PBW deformations that give 
graded skew Clifford 
algebras.
Again, let $X\cong k^n$ with $k$-basis $x_1,\ldots, x_n$.
We fix a graded algebra $H$ generated in degree $2$
by a normalizing sequence $y_1, \ldots, y_n$ in $H$
with
Hilbert series $$\Hilb(H,t)=\frac{1}{(1-t^2)^n}\, .$$
We next consider the graded Koszul algebra $S=\Wedge_\mu \hspace{-.25ex} X$.
Recall that we assume any twisting map $\tau$ defining a twisted
tensor
product $S\ott H$ respects the grading on $S$.
We again write $H_2$ for the homogeneous component of $H$ of $\deg 2$, 
i.e., $H_2=k \text{-span}\{y_1, \ldots, y_n\}$.
\begin{thm}
  Suppose $B$ is the fiber $A_t|_{t=1}$ of a graded deformation $A_t$ of 
  a twisted tensor product algebra 
  $$A=
  \Wedge_\mu \hspace{-.25ex} X
  \ott H\, .$$
  Let $\alpha, \beta, \lambda$ be parameter functions
  as in \cref{eqn:Hlab}
   with  
   $B\cong \chabl$ guaranteed by \cref{SixConditions}. 
   If the twisting map  $\tau$ is 
   upper triangular with respect to $y_1, \ldots, y_n$,
     $\lambda \equiv 0$,
   $\alpha\equiv 0$, 
   and $\text{Im } \beta \subset H_2$,
    then $B$ is a
     graded skew Clifford algebra 
     with Hilbert series $\frac{1}{(1-t)^n}$.
   \end{thm}
   \begin{proof}
The quantum exterior algebra 
    $\Wedge_{\mu}  \hspace{-.25ex} X$ is 
    a graded Koszul algebra with $x_i$ in degree $1$
    and relations
    $$
    \R= k\text{-span}\big\{\{ x_i, x_j \}_{\mu} : 1\leq i,j\leq n \big\}\,  .$$
    Since $\text{Im } \beta \subset H_2$,
$$\beta( \{x_i, x_j\}_{\mu})
    =  \sum_{1\leq m\leq n} c^{ij}_m \,
 y_m$$
 for some scalars $c^{ij}_m$ in $k$ for each $i,j$.
      The $n\times n$-matrices $C_1, \ldots, C_n$  with $C_m = ( c_m^{ij})$ 
are necessarily $\mu$-symmetric.
      
    Note that the relations
    $y_i\ot x_j \ot 1_H - 1_H\ot
    \tau(y_i\ot x_j)$ for $ 1\leq i, j\leq n$ 
    generate the ideal of twisting relations $(\R')$ in
    \cref{twisting-relns-all} since $\tau$ is a twisting map
    and commutes with multiplication in
    $H$ and $\Wedge_{\mu}  \hspace{-.25ex} X$,
    see \cref{eqn:taumm}.
    (That is,  $\tau$ is determined by its values on all $y_i \ot x_j$.)
Then as $\alpha\equiv 0$ and $\lambda \equiv 0$,
 $$
 \begin{aligned}
   B \
   \cong \ T_{\! _H}(\Ho\ot X \ot \Ho) 
    \ \big/ \
    \big(\, 
    &
   \{x_i, x_j\}_{\mu}
    - \sum_{1\leq m\leq n} c^{ij}_m \, y_m,
    \\
   & y_i\ot x_j \ot 1_H - 1_H\ot \tau(y_i\ot x_j)
   :  1\leq i, j\leq n \, 
   \big)
   \end{aligned}
    $$
for $x_i$ in $X$ identified with $1_H\ot x_i 
\ot 1_H$ in $H\ot X \ot H$ for $i=1, \ldots, n$.

      Since $\tau$ is upper triangular and bijective,
it restricts to an isomorphism
$Y_i\ot X\rightarrow X\ot Y_i$
for each $i$ by finite dimensionality.
Thus the $y_1,\ldots,y_n$ are a normalizing sequence
in $B$ since they are a normalizing sequence in $H$.
Since the defining relations are homogeneous for
$x_1,\ldots,x_n$ in degree $1$ and
$y_1,\ldots,y_n$ in degree $2$,
the algebra $B$ is a graded skew Clifford algebra.
Moreover, by the PBW property, a homogeneous
$k$-basis of $B$ is given by the products of
ordered square-free monomials in the $x_i$'s
with elements of a homogeneous $k$-basis of $H$.
Hence
$$
\Hilb(B,t)
=\frac{(1+t)^n}{(1-t^2)^n}
=\frac{1}{(1-t)^n}
\, .
$$
          \end{proof}

\vspace{2ex}

%%%%%%%%%%%%%%%%%%%%%%%%%%%%%%%%%%%%%%
%%%%%%%%%%%%%%%%%%%%%%%%%%%%%%%%%%%%%%
%%%%%%%%%%%%%%%%%%%%%%%%%%%%%%%%%%%%%%
\section{Double Ore extensions}
\label{DOE}

As further examples, we turn next to double Ore extensions of an algebra $H$
as defined by Zhang and Zhang~\cite{ZZ08}.
They were motivated by ongoing efforts to classify Artin--Schelter regular algebras
of small global dimension, and they proved that,
in some generality, double Ore extensions
preserve Artin--Schelter regularity. 
Here we show that double Ore extensions are
strong PBW deformations of their associated graded algebras,
and these associated graded algebras 
are in turn twisted tensor product algebras. 
Thus the theory we have developed in this paper 
may be used to understand double Ore extensions.

Zhang and Zhang~\cite{ZZ08}
defined right and left double Ore extensions,
and then defined double Ore extensions as being both right and left in a compatible way.
We will not need these one-sided versions here.
They also
assume the base field $k$ is algebraically closed, although we do not here.
We first recall the notion of double Ore extension from~\cite{ZZ08} below,
depending on an ordered pair of scalars $(p_{12}, p_{11})$.
In the construction, $p_{12}$ is forced to be nonzero
(see~\cite[Remark 1.4(d)]{ZZ08}), and we will just assume this at the outset
for simplicity here.

\vspace{2ex}
%%%%%%%%%%%%%%%%%%%%%%
\subsection*{Double Ore construction}

We again fix a $k$-algebra 
$H$ throughout this section.
Let $p = (p_{12}, p_{11})$ in  $k^2$ with 
$p_{12}\neq 0$.

\vspace{2ex}

%%%%%%%%%%%%%%%%%%%%%%%%
\begin{definition} \label{def:doubleOre}
{\em 
(cf.~\cite[Definition 1.3 and Convention 1.6(c)]{ZZ08}) 
A {\em double Ore extension} of $H$
is an algebra $B$ for which: 
\begin{itemize}
     \setlength{\itemsep}{.35em}
\item[(i)]  $B$ is generated by $H$ as a subring and indeterminates
  $y_1, y_2$ with
  defining relation
\[
%\begin{equation}\label{eqn:y2y1}
   y_2y_1 = p_{12} \, y_1y_2 + p_{11} \, y_1^2 + \tau_1 \, y_1 +
   \tau_2 \, y_2 + \tau_0
%\end{equation}
\]
for some elements $\tau_0, \tau_1, \tau_2\in H$;
\item[(ii)] 
  $B$ is free as a left and as a right $H$-module,
under multiplication, with basis 
$\{ y_1^{n_1}y_2^{n_2}\mid n_1\geq 0, \ n_2\geq 0\}$;
\item[(iii)]  $Hy_1+Hy_2 \subseteq y_1H+y_2H + H$ \ and \ 
$y_1H+ y_2H\subseteq Hy_1 + Hy_2 + H$.
\end{itemize}

\vspace{1.5ex}

\noindent
A double Ore extension is {\em trimmed} if $\tau_0=\tau_1=\tau_2=0$
and condition (iii)  is replaced by
\begin{itemize}
  \item[\ \  (iii)$'$]
  $Hy_1+Hy_2 = y_1H+y_2H$.
  \end{itemize}
}
\end{definition}

\vspace{2ex}

\begin{remark}
  \label{rk:tau-prime}
  {\em 
The equation in part (i) of the definition above can be rewritten,
in view of part (iii), to obtain the alternate defining relation
\begin{equation*}
 % \label{AltDoubleOreRelation}
  y_1y_2 = p_{12}'\, y_2y_1 + p_{11}'\, y_1^2 + y_1\, \tau_1' + y_2\,
\tau_2' + \tau_0'
\end{equation*}
for scalars $p_{12}'= p_{12}^{-1}$, $p_{11}'=-p_{11}p_{12}^{-1}$, and some $\tau_i'$ in $H$
as in~\cite[(L1)]{ZZ08}.
We do not include this second equation 
in our definition, in comparison with~\cite{ZZ08}, which gives a
complete treatment of both right and left Ore extensions.}
\end{remark}

\vspace{2ex}

We recall from~\cite[Section~1]{ZZ08}
how conditions (i), (ii), and (iii) determine the structure of
a double Ore extension $B$ as given by generators and relations over the subalgebra $H$.
Denote by $M_2(H)$ the algebra of $2\times 2$ matrices with entries in $H$.
Writing elements of $\Ho^{\oplus 2}$ as column vectors, and
$y = \binom{y_1}{y_2}$, $yh = \binom{y_1h}{y_2h}$ for $h\in H$, 
the second half of part (iii) above %, combined with part (ii),  
implies existence of functions $\sigma: \Ho \rightarrow M_2(\Ho)$
and $\delta: \Ho\rightarrow \Ho^{\oplus 2}$ such that for each $h$ in $H$, 
\begin{equation}\label{eqn:yh}
    y h =  \sigma(h) y + \delta(h) . 
  \end{equation}

  \vspace{1ex}
  
  \noindent
  We will write $\sigma (h) =
\Big(\begin{smallmatrix}
      \sigma_{11}(h) &\ \sigma_{12}(h) \\
     \sigma_{21}(h)  & \ \sigma_{22}(h) \end{smallmatrix}\Big)$
and $\delta(h) = \Big( \begin{smallmatrix} \delta_1(h) \\ \delta_2(h)
\end{smallmatrix}\Big)$.

    \vspace{1ex}
    
It follows from  \cref{def:doubleOre} that $\sigma$ is 
an algebra homomorphism that is invertible
in the sense of~\cite[Definition 1.8]{ZZ08}: 
There is an algebra homomorphism $\phi: \Ho \rightarrow M_2(\Ho)$
with
\[
(\sigma^t \, \phi)(h) = (\phi \,\sigma^t)(h) =
  \left(
\begin{smallmatrix}
  h & 0 \\ 0 & h
\end{smallmatrix}
\right)
    \quad\text{ for all } h \in \Ho
    \, ,
  \]
where $\sigma^t$ is the transpose of $\sigma$
and the products $\sigma^t \, \phi$ and $\phi \,\sigma^t$ lie in $M_2(\End_k(H))$. 
The homomorphism $\phi$ may be used to rewrite~\cref{eqn:yh} 
in the other order, see~\cite[E1.9.1]{ZZ08}:
\begin{equation}\label{eqn:hy}
h (y_1, y_2) \ \ = \ \ (y_1,y_2)
\Big(\begin{smallmatrix}
  \phi_{11}(h) &\  \phi_{12}(h) \\
                           \phi_{21}(h) &  \ \phi_{22}(h)
                           \end{smallmatrix}\Big)                            
   + ( \delta_1 ' (h) , \delta_2 ' (h))
\end{equation}
where 
\begin{eqnarray*}
  \delta_1 ' (h) & = & - \delta_1(\phi_{11}(h)) - \delta_2(\phi_{21}(h)) , \\
  \delta_2 ' (h) & = & - \delta_1(\phi_{12}(h)) - \delta_2(\phi_{22}(h)) . 
\end{eqnarray*}

Returning to~\cref{eqn:yh}, 
it also follows  from \cref{def:doubleOre} that $\delta$ is a
$\sigma$-derivation, that is, 
$\delta(h\ell) = \delta(h) \ell + \sigma(h) \delta(\ell)$
for all $h, \ell\in H$. 
The notation 
\[
    B = H_p[y_1,y_2; \sigma, \delta, \tau]
\] 
is used in~\cite{ZZ08} for the corresponding double Ore extension,
where $\tau = (\tau_0,\tau_1,\tau_2)$, the triple of elements from $H$
in Definition~\ref{def:doubleOre}(i) above.
Note that by the definitions, 
the special case of a trimmed double Ore extension of $H$ 
is a double Ore extension $B$
for which $\delta$ of~\cref{eqn:yh} is the zero map and $\tau_0 = \tau_1 = \tau_2 =0$.
This is denoted $\Ho_p[y_1,y_2;\sigma, 0,0]$, or more simply $\Ho_p[y_1,y_2;\sigma]$.

\vspace{2ex}

%%%%%%%%%%%%%%%%%%%%%%%%%%%%%%%%%%%%%%%%%5
\subsection*{Double Ore extensions as PBW deformations 
  of trimmed extensions}
We next observe that double Ore extensions are strong PBW deformations
of their trimmed versions (see \cref{PBWdefn}).
We regard any double Ore extension
$$B = H_p[y_1,y_2; \sigma, \delta,
\tau]$$
as a filtered algebra for $H$ in degree $0$ and $\deg y_1=\deg y_2=1$.
This algebra
may be realized as a quotient of $T_H(H\ot V \ot H)$
for $V=ky_1\oplus ky_2$.
Here the quotient is determined by
replacing $y_i$ in the relations in \cref{def:doubleOre}
by $1_H\ot y_i\ot 1_H$ in $H\ot V\ot H$.

%%%%%%%%%%%%%%%%%%%%%%%%%%%%%
\begin{lemma}
\label{DOEasPBWdef}
Every double Ore extension $H_p[y_1,y_2;\sigma,\delta,\tau]$
is a strong PBW deformation
of the corresponding trimmed extension $H_p[y_1,y_2;\sigma]$.
\end{lemma}

\begin{proof}
By part (ii) of Definition~\ref{def:doubleOre}, 
the associated graded algebra $\gr B$ (see \cref{AssGrDefn})
has $0$-th graded component $(\gr B)_0 = \Ho$ and $n$-th graded component
$(\gr B)_n$
that is free as a left and as a right $\Ho$-module
with basis the image of $\{y_1^{n_1}y_2^{n_2}: n_1 + n_2 = n\}$
in $(\gr B)_n$.
Moreover, in view of~\cref{def:doubleOre}(i)
and~\cref{eqn:yh}, in $\gr B$, 
$$y_2 y_1 = p_{12} \, y_1 y_2 + p_{11} \, y_1^2
\quad\text{ and }
y h = \sigma (h) y
\qquad\text{ for all }h\in \Ho,
$$
where we have abused notation and written $y_i$ here for its 
image in $\F_1(B)/\F_0(B)$. 
Therefore, in view of~\cref{def:doubleOre}(ii), 
\[
  \gr B \cong H_p[y_1,y_2; \sigma, 0 , 0] = H_p[y_1,y_2; \sigma] .
\] 
Now $H_p[y_1,y_2;\sigma]$
is also the homogeneous version of
$H_p[y_1,y_2; \sigma,\delta,\tau]$
as defined in \cref{eqn:hvB},
viewing both as quotients of $T_H(H\ot V \ot H)$.
It follows that, under~\cref{defn:strongPBW}, 
$H_p[y_1,y_2; \sigma,\delta,\tau]$ is a strong PBW deformation
of $H_p[y_1,y_2;\sigma]$.
\end{proof}

\vspace{2ex}

\subsection*{Trimmed extensions as twisted tensor products}
Next let
\begin{equation}\label{eqn:Sp}
    S = S_p = k \langle y_1, \, y_2 : y_2y_1 - p_{12}\, y_1y_2 - p_{11}\, y_1^2 \rangle 
  \end{equation}
  with $\deg y_1=\deg y_2=1$ as before.
  Note that $S$ is isomorphic as a graded algebra either to a quantum plane 
(when $p_{12}\neq 1$ or $p_{11}= 0$) 
  or to a Jordan plane (when $p_{12}=1$ and $p_{11} \neq 0$),
  and $S$ is Artin--Schelter regular of global 
dimension~2, 
see~\cite[Theorem~0.1]{Zhang1998},~\cite[Remark~1.4(b) and Theorem~0.2]{ZZ08},~\cite[Example~2.1.2 
and Theorem~2.2.1]{Rogalski15},
and~\cite[Example 1.9]{Rogalski24}. 
Moreover, $S$ is Koszul since the ideal of relations is
principal, see~\cite[Section~6]{Froberg},  
with basis
$\{ y_1^{n_1}y_2^{n_2} : n_1\geq 0, \ n_2\geq 0\}$
as a $k$-vector space.

A trimmed double Ore extension 
$B = H_p[y_1,y_2;\sigma]$
can be seen to be isomorphic, as an algebra, to
a twisted tensor product of $S$ and $H$:
By Definition~\ref{def:doubleOre}(i), $H$ and $S$ are subalgebras of $B$
in this trimmed case, and by Definition~\ref{def:doubleOre}(ii), there is
a vector space isomorphism $S\ot H \cong B\cong H\ot S$
with $S$ and $H$ injecting into the separate components.
Here, $H$ is concentrated in degree $0$.
Therefore,
$$
B\cong S\ot_t H
$$
as algebras
for some graded twisting map $t: H\ot S\rightarrow S\ot H$ as claimed;
see~\cite{CSV}.
(We use $t$ instead of $\tau$ here  
for ease of comparison with~\cite{ZZ08}.) 
By~\cref{eqn:hy}, the twisting map is given by
\begin{equation}\label{eqn:thy}
  t( h \ot y_i) = y_1\ot \phi_{1i}(h)  + y_2 \ot \phi_{2i}(h)
  \quad\text{ for all }
  h\in \Ho \text{ and } i = 1, 2
  \, .
\end{equation}
That is, $t$ is defined by the above values, extended to
all of $S$ by requiring~\cref{eqn:taumm} to hold. 

\vspace{2ex}

%%%%%%%%%%%%%%%%%%%%%%%%%%%%%%%%%%%%%%%%%%%%%% 
\subsection*{PBW deformations of
  trimmed extensions as double Ore extensions}
We explained above 
that a double Ore extension $H_p[y_1,y_2;\sigma,\delta,\tau]$
is a strong PBW deformation of
the corresponding trimmed double Ore extension $H_p[y_1,y_2;\sigma]\cong S\ot_t H$.
We will show that conversely, any strong PBW deformation of $S\ot_t H$
is a double Ore extension.
We will need the following notation for 
the relevant sets of relations:
$$
\begin{aligned}
\R   &=  \Span_k \{ y_2\ot y_1 - p_{12} \, y_1\ot y_2 - p_{11} \, y_1\ot
           y_1 \}
           &&\quad\text{(Koszul relations),} \\
%\R ' & = & \Span_k \{y_i\ot h - \sigma_{i1}(h) \ot y_1 - \sigma_{i2}(h)\ot y_2 \mid
%               i = 1,2\} . 
 \R ' &=  \Span_k \{h\ot y_i - t(h\ot y_i) 
            : i = 1,2, \ h\in H\}
            &&\quad\text{(twisting relations).}
          \end{aligned}
          $$
          Recall that
          we assume the twisting map $t$ is graded in any twisted
          tensor product $S\ot_t H$
          and recall
          the notation $\chabl$ from~\cref{eqn:Hlab} for PBW deformations of 
$S\ot_t H$.

\begin{thm}\label{thm:doubleOre}
Every double Ore extension $H_p[y_1,y_2; \sigma,\delta,\tau]$ 
is a strong PBW deformation of its corresponding
twisted tensor product algebra $S \ot_t  H$.
Conversely, every strong PBW deformation of 
a twisted tensor product algebra $S\ot_t H$
is a double Ore extension.
\end{thm}

\begin{proof}
  By   \cref{DOEasPBWdef},
a double Ore extension
  $\Ho_p[y_1,y_2; \sigma,\delta,\tau]$
  is a strong PBW deformation of
  the trimmed double Ore extension
  $H_p[y_1, y_2; \sigma]$,
  viewing both as quotients of $T_H(H\ot V \ot H)$.
  We saw in the last subsection that
  every trimmed double Ore extension 
  is isomorphic to a twisted tensor product $S\ot_{t} H$.
See also  \cref{RewritingTwistedProduct}  
and 
\cref{FilteredAlgAsQuotients}.
  Thus the
  double Ore extension is a strong PBW deformation
  of the twisted tensor product $S\ot_t H$.

  Specifically, $\Ho_p[y_1,y_2; \sigma,\delta,\tau]$
  is isomorphic to $\chabl$ for parameter functions $\lambda,\alpha,\beta$
  obtained from double Ore extension data as follows.
Using \cref{eqn:hy}, we may rewrite the lower-degree terms
in the defining relation (i) of the double Ore extension
(see~\cite[(L1)]{ZZ08}) as
$$
\tau_1 \, y_1+\tau_2 \, y_2+\tau_0
= -p_{12}\, y_1\, \tau'_1 - p_{12}\, y_2\, \tau'_2 - p_{12}\, \tau'_0
$$
for $\tau'_0$, $\tau'_1$, $\tau'_2$
in $H$
defined by (see \cref{rk:tau-prime}) 
$$
\begin{aligned}
\tau'_1&= - p_{12}^{-1}\, \phi_{11}(\tau_1)-p_{12}^{-1}\, \phi_{12}(\tau_2),\\
\tau'_2&=-p_{12}^{-1}\, \phi_{21}(\tau_1)-p_{12}^{-1}\, \phi_{22}(\tau_2),\\
\tau'_0&=-p_{12}^{-1}\, \tau_0-p_{12}^{-1}\, \delta'_1(\tau_1)-p_{12}^{-1}\,\delta'_2(\tau_2)
\, .
\end{aligned}
$$
We set $\R=k\text{-span}\{r\}$ for
\begin{equation}
  \label{littler}
r=
y_1\otimes y_2
- p_{12}' \, y_2\ot y_1
-p_{11}'\, y_1\otimes y_1 . 
\end{equation}
(This is a scalar multiple of $y_2\ot y_1-p_{12}y_1\ot y_2 - p_{11}y_1\ot y_1$;
again, see \cref{rk:tau-prime}.)
The parameter functions $\alpha:\R\to V\otimes H$
and $\beta:\R\to H$
(see \cref{ReplaceAlpha})
may be defined by
\begin{equation}
%  \label{littlerab}
\alpha(r)=y_1\otimes\tau'_1+y_2\otimes\tau'_2
\qquad\text{ and }\qquad
\beta(r)=\tau'_0
\, .
\end{equation}
The parameter function 
$\lambda: \R '\rightarrow H$ is given by the 
functions $\delta_i'$ (see~\cref{eqn:hy} and~\cref{eqn:thy}):
\[
   \lambda( h\ot y_i - t(h\ot y_i))
   = \delta_i ' (h)
   \qquad\text{ for } h \text{ in } H
   \, .
\]

Conversely, let $B$ be a strong PBW deformation of
a twisted tensor product algebra $S\otimes_t H$
(for a
degree-preserving twisting map $t$). 
By~\cref{SixConditions}
and \cref{ReplaceAlpha},
we may assume that $B=\chabl$
for some parameter functions
$\lambda: \R' \to H$,
$\alpha:\R\to V\otimes H$,
and $\beta:\R\to H$,
where $\R=k\text{-span}\{ r \}$ as in \cref{littler}.
We may write
$$
\alpha(r)=y_1\otimes\tau_1'+y_2\otimes\tau_2'
\qquad\text{ and }\qquad
\beta(r)=\tau_0'
$$
for some $\tau_0'$, $\tau_1'$, $\tau_2'$
in $H$.

The deformed twisting relations
(in terms of $\lambda$) give
$$
Hy_1+Hy_2\subset y_1H+y_2H+H
\, .
$$
Since $t:H\otimes V\to V\otimes H$ is bijective,
we may rewrite this containment in the opposite
order,
$$
y_1H+y_2H\subset Hy_1+Hy_2+H
\, ,
$$
giving Condition~(iii)
of \cref{def:doubleOre}.

By this last inclusion, we may rewrite
the deformed quadratic relation
$$
y_1y_2 
=
p_{12}'\, y_2y_1+p_{11}'\, y_1^2 
+y_1\, \tau_1'+y_2\, \tau_2'+\tau_0'
\, 
$$
by first multiplying by $(p_{12}')^{-1} = p_{12}$ and then
replacing the degree~1 terms to obtain
$$
y_2y_1 
=
p_{12}\, y_1y_2+p_{11}\, y_1^2 
+\tau_1\, y_1+\tau_2\, y_2+\tau_0
$$
for some $\tau_0,\tau_1,\tau_2$ in $H$.
Thus Condition~(i)
of \cref{def:doubleOre}
holds.

Finally, since $B$ is a strong PBW deformation,
the canonical map $S\otimes_t H\to\gr B$
is an isomorphism. The ordered monomials
$
\{y_1^{n_1}y_2^{n_2}:n_1,n_2\geq 0\}
$
form a basis of $S\otimes_t H$ as both a left
and a right $H$-module. 
 We lift this to a basis
of $B$ as both a left and a right $H$-module
to confirm that
Condition (ii) of \cref{def:doubleOre} holds.
Thus $B$ is 
a double Ore extension.
\end{proof}

Given such a twisted tensor product algebra $S\ot_t H$ with $S = S_p$,
~\cref{SixConditions}
and ~\cref{thm:doubleOre}
may be used to understand the possible parameter functions defining
double Ore extensions.

\vspace{2ex}

%%%%%%%%%%%%%%%%%%%%%%%%%%%%%%%%%%%%%%%%%%
%%%%%%%%%%%%%%%%%%%%%%%%%%%%%%%%%%%%%%%%%%
%%%%%%%%%%%%%%%%%%%%%%%%%%%%%%%%%%%%%%%%%%
\section{Acknowledgments}

The authors thank Michaela Vancliff for helpful comments.
The first author was partially supported by Simons grant 949953.
The second author was partially supported by Simons grant 00013813.  

%%%%%%%%%%%%%%%%%%%%%%%%%%%%%%%%%%%%%%%%%%%%
%%%%%%%%%%%%%%%%%%%%%%%%%%%%%%%%%%%%%%%%%%%%

 %%%%%%%%%%%%%%%%%%%%%%%%%%%%%%%%%%%%%%%%%%%%
 %%%%%%%%%%%%%%%%%%%%%%%%%%%%%%%%%%%%%%%%%%%%
 %%%%%%%%%%%%%%%%%%%%%%%%%%%%%%%%%%%%%%%%%%%%
 %%%%%%%%%%%%%%%%%%%%%%%%%%%%%%%%%%%%%%%%%%%%
 %%%%%%%%%%%%%%%%%%%%%%%%%%%%%%%%%%%%%%%%%%%%

\end{document}